\documentclass[11pt]{amsart}
\usepackage[margin=1in,letterpaper,portrait]{geometry}
\usepackage{latexsym,amsmath,amssymb,verbatim, tikz}
\usepackage{graphicx}
\usepackage{mathrsfs}
\usepackage{amsfonts}
\usepackage{booktabs}
\usepackage{amsthm}
\usepackage{longtable,array}
\usepackage{graphicx}
\usepackage{caption}
\usepackage{enumerate,enumitem}
\usepackage{tikz-cd}
\usetikzlibrary{fit}
\usepackage{rotating}
\usepackage[all]{xy}
\usepackage[titletoc, title]{appendix}
\usepackage{amscd}
\usepackage{float}
\usepackage[hypertexnames=false]{hyperref}
\usepackage{caption}
\usepackage[utf8x]{inputenc}
\usepackage{adjustbox} 
\usepackage[normalem]{ulem}   
\usepackage{xcolor}           
\usepackage{longtable,booktabs,array}
\usepackage{pdflscape}
\newcolumntype{L}[1]{>{\raggedright\arraybackslash\linespread{1.35}\selectfont}p{#1\textwidth}}
\theoremstyle{plain}
   \newtheorem{theorem}{Theorem}[section]
   
   \newtheorem{proposition}[theorem]{Proposition}
   
   \newtheorem{lemma}[theorem]{Lemma}
   \newtheorem{corollary}[theorem]{Corollary}

   \newtheorem{maintheorem}{Theorem}

\theoremstyle{definition}

   \newtheorem{example}[theorem]{Example}

   \newtheorem{remark}[theorem]{Remark}

\newlength{\bibitemsep}
\newlength{\bibparskip}
\let\oldthebibliography\thebibliography
\renewcommand\thebibliography[1]{%
  \oldthebibliography{#1}%
  \setlength{\parskip}{\bibitemsep}%
  \setlength{\itemsep}{\bibparskip}%
}

\numberwithin{equation}{section}

\newcommand{\ch}{{\operatorname{ch}}}

\numberwithin{equation}{section}
\makeatletter
\def\section{\def\@secnumfont{\mdseries}\@startsection{section}{1}%
  \z@{.7\linespacing\@plus\linespacing}{.5\linespacing}%
  {\normalfont\scshape\centering}}
\def\subsection{\def\@secnumfont{\bfseries}\@startsection{subsection}{2}%
  {\parindent}{.5\linespacing\@plus.7\linespacing}{-.5em}%
  {\normalfont\bfseries}}
\makeatother

\newlength{\mysizetiny}
\newlength{\mysizesmall}
\newlength{\mysize}
\newlength{\mysizelarge}
\title[Newton polytopes and prime modules]{Newton polytopes and prime modules of quantum affine algebras}
\author{Irfan Habib}
\address{Technical University of Munich, TUM School of Computation, Information and Technology, Department
of Mathematics, Boltzmannstr. 3, 85748 Garching bei M\"unchen, Germany.}
\email{irfan.habib@tum.de}

\author{Deniz Kus}
\address{Technical University of Munich, TUM School of Computation, Information and Technology, Department
of Mathematics, Boltzmannstr. 3, 85748 Garching bei M\"unchen, Germany.}
\email{deniz.kus@tum.de} 

\author{Jian-Rong Li}
\address{Faculty of Mathematics, University of Seville, Calle Tarfia s/n, 41012 Seville, Spain,
ORCID: 0000-0001-7896-7391.}
\email{lijr07@gmail.com}

\author{Tomasz Prze\'zdziecki}
\address{Faculty of Mathematics, University of Vienna, Oskar Morgenstern Platz 1, 1090 Vienna, Austria, ORCID: 0000-0001-9700-1007.}
\email{tomasz.przezdziecki@univie.ac.at}

\date{}

\begin{document}

\begin{abstract}
A recursive construction of simple modules of quantum affine algebras via facet normals of Newton polytopes of normalized truncated $q$-characters was introduced in \cite{early2024tropical}, together with the conjecture that every module arising in the recursion is prime and that every prime simple module in the corresponding Hernandez--Leclerc category arises at some step of the recursion. We prove this conjecture for all simply-laced cases of finite cluster type and all height functions, and show that in these cases the recursion stabilizes at the set of non-frozen prime simple modules. We also verify the primeness part of the conjecture for the first two recursion steps in the cases $(A_2,5)$ and $(D_4,2)$ beyond finite cluster type, where some facet normals are not $g$-vectors of cluster variables and correspond to prime imaginary modules, one of which is a new example.
\end{abstract}


\setcounter{tocdepth}{1}
\maketitle

\tableofcontents

\section{Introduction}
\label{sec:introduction}

\subsection{Quantum affine algebras and prime modules}
The finite-dimensional representations of a quantum affine algebra $\mathbf{U}_q$ \cite{Drinfeld1987,Jimbo1985} associated with a finite-dimensional simple Lie algebra $\mathfrak g$ form a rich monoidal category, which plays an important role in representation theory, integrable systems and the study of the Yang--Baxter equation. Its simple objects (of type $1$) are parametrized by Drinfeld polynomials, or equivalently by dominant highest $l$-weights \cite{CP95}, whereas the structure of their tensor products is far from understood. A basic problem is to determine the \emph{prime} simple modules, that is, the nontrivial simple modules which are not isomorphic to a tensor product of two nontrivial simple modules; a classification in terms of Drinfeld polynomials is known only in type $A_1$ and remains a challenging problem in general. A simple module is called \emph{real} if its tensor square is simple \cite{Leclerc2003Imaginary}, and \emph{imaginary} otherwise. A fundamental tool for studying prime simple modules is the cluster-algebra approach of Hernandez and Leclerc \cite{HL10a,HernandezLeclerc2016,HL21Conf}, who introduced monoidal subcategories $\mathcal C_\ell$, $\ell\in\mathbb N$, of finite-dimensional $\mathbf{U}_q$-modules, depending on a height function $\xi$, whose Grothendieck rings are cluster algebras. In the resulting monoidal categorifications, cluster monomials are mapped to classes of real simple modules and cluster variables to classes of real prime simple modules  \cite{HL10a, KashiwaraKimOhPark2022, KashiwaraKimOhPark2024, qin2017triangular}, so that cluster mutation provides a systematic way to construct prime simple modules. Building on this, several families of prime simple modules have been studied in this framework and by related combinatorial methods: prime snake modules of types $A$ and $B$ correspond to cluster variables \cite{DuanLiLuo2019}, the prime objects in certain Hernandez--Leclerc categories of type $A$ were classified in \cite{BritoChari2019} and their classical decompositions determined in \cite{BarthKus2024}, primality and prime factorizations were studied via $q$-factorization graphs in \cite{BritoMouraSilva2025,MouraSilvaCJM24}, and in type $A$ the prime modules corresponding to two-column tableaux were classified via the Grassmannian realization in \cite{EarlyLi2025Prime}.

Not every prime simple module is real, and imaginary prime modules cannot correspond to cluster variables. Several constructions of imaginary modules are known. Imaginary elements of dual canonical bases were constructed in \cite{Leclerc2003Imaginary}, leading to examples of imaginary simple modules of quantum affine algebras. The prime simple modules of type $A$ whose Drinfeld polynomials are supported on a single node were classified in \cite{BritoChari2023}, where imaginary modules were also constructed as composition factors of tensor products of higher-order Kirillov--Reshetikhin modules with their duals, as well as further examples in type $D_4$. Tensor products of snake modules of type $A$ and, under certain conditions, their socles were studied in \cite{BritoMoura2026}, leading to new families of imaginary simple modules. One-parameter families of stable imaginary elements of the dual canonical basis were constructed for all finite types in \cite{LeePark2026} using crystal bases and quantum twist automorphisms, and generalized quantum Schur--Weyl duality turns them into families of imaginary modules over untwisted quantum affine algebras.

On the other hand, real simple modules have been characterized in special situations. In type $A$, real simple modules correspond to square-irreducible representations of $p$-adic general linear groups, and the square-irreducible representations among the regular ones are classified in \cite{LapidMinguez2018}. In \cite{Sakamoto2025}, the real and imaginary simple modules were classified in certain monoidal categorifications of cluster algebras of affine type; in particular, the conjecture of \cite{HL10a} that real simple modules correspond exactly to cluster monomials holds in these categories. Since cluster mutation only produces real modules, these imaginary examples motivate methods for constructing prime modules beyond cluster mutation.
\subsection{Newton polytopes and prime modules}
A Newton-polytope construction of simple modules was introduced in \cite[Section~8]{early2024tropical} for quantum affine algebras, and the present paper studies this construction when $\mathfrak g$ is of simply-laced type. Let $L(m)\in\mathcal C_\ell$ be a simple module with dominant highest $l$-weight monomial $m$. The normalized truncated $q$-character of $L(m)$ is $Q_m:=m^{-1}\widetilde\chi_q(L(m))$, where $\widetilde\chi_q$ denotes the truncated $q$-character associated with $\mathcal C_\ell$ \cite{HL10a}. We consider the Newton polytope $\operatorname{Newt}(Q_m)$ of $Q_m$ with respect to the variables $A_{i,r}^{-1}$, where $A_{i,r}$ are the simple-root monomials \cite{FrenkelReshetikhin1999}. Starting from the collection $\mathcal M^{(0)}$ of all Kirillov--Reshetikhin modules in $\mathcal C_\ell$, collections $\mathcal M^{(d)}$, $d\ge0$, of simple modules are constructed recursively via the Newton polytopes
\[
P^{(d)}=\sum_{L(m)\in\mathcal M^{(d)}}\operatorname{Newt}(Q_m).
\]
A nonzero integral vector is called primitive if the greatest common divisor of its coordinates is $1$. The primitive outward normal of each facet of $P^{(d)}$ determines a Laurent monomial in the variables $Y_{i,r}$, which becomes dominant after multiplication by the minimal nonnegative powers of the highest $l$-weight monomials of the frozen Kirillov--Reshetikhin modules. The simple modules with the resulting dominant monomials form the next collection $\mathcal M^{(d+1)}$. It is conjectured in \cite[Conjecture~8.5]{early2024tropical} that every module in $\mathcal M^{(d)}$ is prime for all $d\ge0$, and that every prime simple module in $\mathcal C_\ell$ belongs to $\mathcal M^{(d)}$ for some $d\ge0$. This construction can also produce prime imaginary simple modules (see Section~\ref{sec:beyond}).

\subsection{Finite cluster type}

We first consider the case where the cluster algebra $\mathcal A_\ell\cong K_0(\mathcal C_\ell)$ is of finite cluster type; these cases are classified in \cite[Section~13.2, Table~1]{HL10a}. For $\mathfrak g$ simply-laced, the pairs $(\mathfrak g,\ell)$ of finite cluster type and their cluster types are the following:
\begin{center}
\begin{tabular}{c|c|c|c|c|c|c|c}
$(\mathfrak g,\ell)$ & $(A_1,\ell)$ & $(\mathfrak g,1)$ & $(A_2,2)$ & $(A_2,3)$ & $(A_2,4)$ & $(A_3,2)$ & $(A_4,2)$\\
\hline
cluster type & $A_\ell$ & type of $\mathfrak g$ & $D_4$ & $E_6$ & $E_8$ & $E_6$ & $E_8$
\end{tabular}
\end{center}
Although the initial quiver of $\mathcal A_\ell$ may contain oriented cycles, in each of these cases its mutable part is mutation-equivalent to a Dynkin quiver. Let $\mathcal X$ be the set of non-frozen cluster variables of $\mathcal A_\ell$, and let $\Sigma_g$ be the $g$-vector fan of $\mathcal A_\ell$. A key ingredient is the relation between $\Sigma_g$ and the Newton polytopes of the $F$-polynomials $F_x$, $x\in\mathcal X$: the Minkowski sum
\[
P_{\mathcal X}:=\sum_{x\in\mathcal X}\operatorname{Newt}(F_x)
\]
is a generalized associahedron, that is, its outer normal fan is $\Sigma_g$. This was shown for acyclic initial seeds in \cite{BazierMatteEtAl2024} and for arbitrary initial seeds of simply-laced finite type in \cite{BazierMatteThesis2020}; see also \cite{PadrolPaluPilaudPlamondon2023}. If $P_{\mathcal S}:=\sum_{x\in\mathcal S}\operatorname{Newt}(F_x)$ is full-dimensional for a subset $\mathcal S\subseteq\mathcal X$, then every primitive outward facet normal of $P_{\mathcal S}$ is the $g$-vector of a non-frozen cluster variable (see Theorem~\ref{thm:finite-fan}). For every $x\in\mathcal X$, the normalized truncated $q$-character of the corresponding simple module $L(m_x)$ is obtained from $F_x$ by substituting suitable variables $A_{i,r}^{-1}$ for the $y$-variables, so that $\operatorname{Newt}(Q_{m_x})=\operatorname{Newt}(F_x)$ (see Lemma~\ref{lem:finite-qF}). It follows by induction that $P^{(d)}_{}=P_{\mathcal S_d}$ for certain subsets $\mathcal S_d\subseteq\mathcal X$, and that every module in $\mathcal M^{(d)}$ is of the form $L(m_x)$ for a cluster variable $x$ and hence prime (see Theorem~\ref{thm:recursion-cluster} and Corollary~\ref{cor:finite-facet-prime}).
Another ingredient is the fact that in finite cluster type the extended cluster monomials form a basis of $\mathcal A_\ell$; this was shown in \cite[Corollary~3]{CalderoKeller2008} in the coefficient-free case and in \cite[Theorem~4.3.1]{IltenNajeraTreffinger2025} with frozen variables. Since extended cluster monomials correspond to classes of simple modules \cite{HL10a,qin2017triangular,KashiwaraKimOhPark2024} and these classes form a basis of $K_0(\mathcal C_\ell)$, every simple module in $\mathcal C_\ell$ corresponds to an extended cluster monomial, and the prime simple modules are precisely those corresponding to cluster variables (Proposition~\ref{prop:finite-primes}). It therefore remains to show that the $g$-vector of every non-frozen cluster variable occurs as a primitive outward facet normal of $P^{(d)}_{}$ for some $d\ge0$. We prove this for all pairs $(\mathfrak g,\ell)$ in the table above in Section~\ref{sec:facet-realization}: the proof is elementary for $\mathfrak g$ of type $A_1$, uses Auslander--Reiten theory, torsion-free classes, Ext-injective objects and perpendicular categories of representations of Dynkin quivers for $\ell=1$, and is computational for the remaining five pairs. Combining these results, we obtain the following theorem (see Theorem~\ref{thm:finite-main}).

\begin{maintheorem}\label{thm:intro-finite-prime}
Assume that $\mathcal A_\ell$ is of finite cluster type, and let $\xi$ be an arbitrary height function. Then:
\begin{enumerate}[label=\textup{(\roman*)}]
\item every module in $\mathcal M^{(d)}$ is prime for all $d\ge0$;
\item every prime simple module in $\mathcal C_\ell$ belongs to $\mathcal M^{(d)}$ for some $d\ge0$;
\item there exists $d_0\ge1$ such that $\mathcal M^{(d)}$ is the set of all non-frozen prime simple modules for~all~$d\ge d_0$.
\end{enumerate}
\end{maintheorem}
In particular, $P^{(d)}_{}=P_{\mathcal X}$ for all $d\ge d_0$, so the recursive polytopes stabilize at a generalized associahedron (see Theorem~\ref{thm:recursion-cluster}(2) and Theorem~\ref{thm:finite-fan}(1)).

\subsection{Beyond finite cluster type}
Beyond finite cluster type, Theorem~\ref{thm:finite-fan}(2) is no longer available, and primitive outward facet normals need not be $g$-vectors of cluster variables. We study the pairs $(A_2,5)$ and $(D_4,2)$, in which $P^{(1)}_{}$ already has primitive outward facet normals that are not $g$-vectors of cluster variables.

\begin{maintheorem}\label{thm:intro-beyond-prime}
Let $(\mathfrak g,\ell)\in\{(A_2,5),(D_4,2)\}$, with the height functions fixed in Section~\ref{sec:beyond}. Then every module in $\mathcal M^{(1)}$ and $\mathcal M^{(2)}$ is prime. More precisely:
\begin{enumerate}[label=\textup{(\roman*)}]
\item For $(A_2,5)$, the polytope $P_{}^{(0)}$ has $208$ facets, all of whose primitive outward normals are $g$-vectors of cluster variables. The polytope $P_{}^{(1)}$ has $1040$ facets; $1036$ of their primitive outward normals are $g$-vectors of cluster variables, and the remaining four correspond to prime imaginary modules.
\item For $(D_4,2)$, the polytope $P_{}^{(0)}$ has $40$ facets, all of whose primitive outward normals are $g$-vectors of cluster variables. The polytope $P_{}^{(1)}$ has $195$ facets; $193$ of their primitive outward normals are $g$-vectors of cluster variables, and the remaining two correspond to prime imaginary modules.
\end{enumerate}
\end{maintheorem}

The assertions for $(A_2,5)$ are proved in Proposition~\ref{prop:beyond-A2-stage0} and Theorem~\ref{thm:beyond-A2-stage1}, and those for $(D_4,2)$ in Proposition~\ref{prop:beyond-D4-stage0} and Theorem~\ref{thm:beyond-D4-stage1}.
Theorem~\ref{thm:intro-beyond-prime} shows that, beyond finite cluster type, the construction produces prime simple modules that are imaginary and hence do not correspond to cluster variables. Except for one of the four modules for $(A_2,5)$, these imaginary modules already appear in the literature \cite{BritoChari2023,early2024tropical,EarlyLi2025Prime,Leclerc2003Imaginary,LeePark2026,Sakamoto2025}; to the best of our knowledge, the remaining one is new (see Remarks~\ref{rem:beyond-A2-literature} and~\ref{rem:beyond-D4-literature}).

\subsection*{Organization} Section~\ref{sec:basic-definitions} recalls the Hernandez--Leclerc categories, truncated $q$-characters, Newton polytopes and the recursive collections $\mathcal M^{(d)}$. In Section~\ref{sec:finite} we show that in finite cluster type every module in $\mathcal M^{(d)}$ is prime, and in Section~\ref{sec:facet-realization} that the $g$-vector of every non-frozen cluster variable occurs as a primitive outward facet normal of some $P^{(d)}_{}$; together this proves Theorem~\ref{thm:intro-finite-prime}. Section~\ref{sec:beyond} proves Theorem~\ref{thm:intro-beyond-prime} and compares the imaginary modules with previously known examples. Appendix~\ref{app:computation} describes the computational data and how they verify the facet computations and mutation sequences, and Appendix~\ref{app:multisegment-tableau-methods} recalls the multisegment and tableau correspondences, the Zelevinsky involution and the algorithm for computing dual canonical basis elements used in the proof of Theorem~\ref{thm:beyond-A2-stage1}.

\subsection*{Acknowledgments}
J.L. was supported by the Beatriz Galindo Senior grant BG24/00114 from the Spanish Ministry of Science,
Innovation and Universities. T.P. was supported by the EPSRC grant EP/W022834/1, \emph{Kac--Moody quantum symmetric pairs, KLR algebras and generalized Schur--Weyl duality}, and by the Austrian Science Fund (FWF) grant PAT9039323. D.K. was partially funded by the Deutsche Forschungsgemeinschaft (DFG, German Research Foundation) – grant 562506224.

\section{Truncated \texorpdfstring{$q$}{q}-characters and Newton polytopes} \label{sec:basic-definitions}
In this section we fix our conventions and recall Hernandez--Leclerc
categories \cite{HL10a} and the recursive
construction of Newton polytopes \cite{early2024tropical}.

\subsection{Quantum affine algebras}
We denote by $\mathbb{Z}$, $\mathbb{Z}_+$ and $\mathbb{N}$ the sets of
integers, nonnegative integers and positive integers, respectively, and set
$x_+:=\max\{0,x\}$ for $x\in\mathbb{Z}$. Let $\mathfrak{g}$ be a
finite-dimensional simple complex Lie algebra of simply-laced type, let $I$
be the vertex set of its Dynkin diagram and let $C=(c_{ij})_{i,j\in I}$ be
its Cartan matrix. Let $\Phi$ be the root system of $\mathfrak g$ with simple roots $\alpha_i$, $i\in I$, and let $\Phi^+$ be
the set of positive roots. For $q\in\mathbb{C}^{\times}$ not a root of unity, we denote by $\mathbf{U}_q$ the quantum affine algebra
associated with $\mathfrak{g}$, with the central element
specialized to $1$. In Drinfeld's second realization it is generated over
$\mathbb{C}$ by the elements
\[
 x_{i,r}^{\pm},\quad h_{i,s},\quad K_i^{\pm1},
 \qquad i\in I,\ r\in\mathbb{Z},\ s\in\mathbb{Z}\setminus\{0\},
\]
subject to certain defining relations; see~\cite{B94}. For $i\in I$ and $r\in\mathbb Z$ the
\emph{simple-root monomial} is defined by
\begin{equation*}
 A_{i,r}:=Y_{i,r-1}Y_{i,r+1}\prod_{j\sim i}Y_{j,r}^{-1}
 \in \mathcal{Y}:=\mathbb{Z}[Y_{j,s}^{\pm1}: j\in I,\ s\in\mathbb{Z}],
\end{equation*}
where $j\sim i$ means that $i$ and $j$ are adjacent in the Dynkin diagram. 
A Laurent monomial $m\in\mathcal{Y}$ is called \emph{dominant} if all its
exponents are nonnegative; we write $\nu_{i,r}(m)$ for the exponent of
$Y_{i,r}$ in $m$. Let $\mathcal C$ be the category of finite-dimensional type-$1$ $\mathbf U_q$-modules. Simple objects of $\mathcal C$ whose Drinfeld
polynomials have all their roots in $q^{\mathbb Z}$ are parametrized by
dominant monomials in $\mathcal Y$ (see \cite{CP95}); we denote by $L(m)$
the simple module with highest $l$-weight monomial $m$. Important
examples are the \emph{Kirillov--Reshetikhin (KR) modules}
$W^{(i)}_{k,r}:=L(m^{(i)}_{k,r})$ for $i\in I$, $k\in\mathbb N$ and
$r\in\mathbb Z$, where
\begin{equation*}
  m^{(i)}_{k,r}:=\prod_{a=0}^{k-1}Y_{i,r-2a}.
\end{equation*}
A simple finite-dimensional $\mathbf{U}_q$-module $S$ is called
\emph{prime} if it is not isomorphic to the trivial module and there are no
non-trivial simple finite-dimensional modules $S_1,S_2$ with
$S\cong S_1\otimes S_2$. It is called \emph{real} if $S\otimes S$ is
simple and \emph{imaginary} otherwise.\medskip 

Fix a \emph{height function} $\xi\colon I\to\mathbb Z$, $i\mapsto\xi_i$,
i.e., $|\xi_i-\xi_j|=1$ whenever $i\sim j$. For $\ell\in\mathbb N$ and
$i\in I$ set
\[
 J_{\xi_i,\ell}:=\{\xi_i,\ \xi_i+2,\ \dots,\ \xi_i+2\ell\}.
\]
The \emph{Hernandez--Leclerc category} $\mathcal{C}_\ell$ associated with
$\xi$ and $\ell$ is the full subcategory of the category of
finite-dimensional type-$1$ $\mathbf U_q$-modules consisting of those modules
all of whose composition factors are of the form $L(m)$, where $m$ lies in
the submonoid of $\mathcal Y$ generated by the $Y_{i,r}$ with $i\in I$ and
$r\in J_{\xi_i,\ell}$. 
\subsection{Monoidal categorification} \label{subsec:monoidalcategorification}
For $i\in I$ and $1\le k\le\ell+1$ set $p_{i,k}:=\xi_i+2(\ell+1-k)$,
so that $J_{\xi_i,\ell}=\{p_{i,\ell+1}<p_{i,\ell}<\dots<p_{i,1}\}$ with
$p_{i,\ell+1}=\xi_i$ and $p_{i,1}=\xi_i+2\ell$. Let $\mathcal A_\ell$ be the cluster algebra, generated as a ring by all
cluster variables (frozen and non-frozen) as in \cite{HL10a}, with initial
seed $(\mathbf z_\ell,\Gamma_\ell)$, where
\[
 \mathbf{z}_\ell=\{z_{i,r}: i\in I,\ r\in J_{\xi_i,\ell}\},
\]
the variables $z_{i,\xi_i}$, $i\in I$, are frozen, and the quiver
$\Gamma_\ell$ has vertex set $\{(i,r): i\in I,\ r\in J_{\xi_i,\ell}\}$ and
arrows
\[
 (i,r)\longrightarrow (j,s)
 \quad\Longleftrightarrow\quad
 c_{ij}\neq 0\ \text{ and }\ s=r+c_{ij},
\]
provided that at least one of the vertices $(i,r)$ and $(j,s)$ is mutable. Let $\Gamma_\ell^{\circ}$ be the full subquiver of $\Gamma_\ell$ on the mutable vertices. Let $\mathcal X$ be the set of non-frozen cluster variables. The category $\mathcal C_\ell$ is a monoidal categorification of
$\mathcal A_\ell$. There is a ring isomorphism
$\iota_\ell\colon\mathcal A_\ell\to K_0(\mathcal C_\ell)$ with
\[
 \iota_\ell(z_{i,p_{i,k}})
 =\bigl[W^{(i)}_{k,\xi_i+2\ell}\bigr]
 =\bigl[L(m^{(i)}_{k,\xi_i+2\ell})\bigr],
 \quad i\in I,\ 1\le k\le\ell+1,
\]
which maps extended cluster monomials to classes of simple modules and cluster
variables (frozen and non-frozen) to classes of prime simple modules (see for example \cite{HernandezLeclerc2016,HL21Conf, KashiwaraKimOhPark2024, qin2017triangular}). In the rest of the paper we abbreviate
\[
 M_{i,k}:=m^{(i)}_{k,\,\xi_i+2\ell}=\prod_{a=0}^{k-1}Y_{i,p_{i,k}+2a},
 \qquad i\in I,\ 1\le k\le\ell+1,
\]
the highest monomial of the KR module attached to the vertex $(i,p_{i,k})$.
Let
\[
 \mathcal Y_\ell:=\mathbb Z[Y_{j,s}^{\pm1}: j\in I,\ s\in J_{\xi_j,\ell}]
 \subseteq\mathcal Y.
\]
Since $Y_{i,p_{i,k}}=M_{i,k}M_{i,k-1}^{-1}$ with $M_{i,0}:=1$, we have that $\mathcal Y_\ell$ is a Laurent polynomial ring in the
$M_{i,k}$. In particular, every monomial $m\in\mathcal Y_\ell$ can
be written uniquely as (see \cite{HL10a})
\[
  m=\prod_{i\in I}\prod_{k=1}^{\ell+1}M_{i,k}^{b_{i,k}},
  \qquad b_{i,k}\in\mathbb Z.
\]

The aim of this paper is to describe the prime
simple objects in $\mathcal{C}_\ell$ for certain pairs $(\mathfrak g,\ell)$
using methods from polyhedral geometry.

\subsection{Truncated \texorpdfstring{$q$}{q}-characters}
For a finite-dimensional $\mathbf U_q$-module $V$,
we denote by $\chi_q(V)$ its $q$-character
\cite{FrenkelReshetikhin1999}, which is a Laurent
polynomial encoding the dimensions of the generalized
$l$-weight spaces of $V$. It is additive on short
exact sequences and multiplicative on tensor products.  By \cite[Theorem~4.1]{FrenkelMukhin2001},
the dominant monomial $m$ occurs in $\chi_q(L(m))$
with multiplicity one, and every other monomial of $\chi_q(L(m))$ is of the
form $mA^{-a}$ with $0\neq a\in\mathbb Z_+^{(I\times\mathbb Z)}$, where
$A^{-a}:=\prod_{(i,r)}A_{i,r}^{-a_{i,r}}$. For an object $V$ of $\mathcal C_\ell$, the \emph{truncated $q$-character}
$\widetilde\chi_q(V)$ is obtained from $\chi_q(V)$ by removing all monomials
which do not lie in $\mathcal Y_\ell$; see \cite{early2024tropical} and \cite{HernandezLeclerc2016}. Set
\[
 \mathcal R_\ell:=\{(i,r): i\in I,\ r+1\in J_{\xi_i,\ell}\setminus\{\xi_i\}\}
 =\bigcup_{i\in I}\{(i,p_{i,\ell}-1),(i,p_{i,\ell-1}-1),\dots,(i,p_{i,1}-1)\}.
\]
Under the bijection $(i,p_{i,k}-1)\leftrightarrow(i,p_{i,k})$,
$1\le k\le\ell$, the set $\mathcal R_\ell$ is identified with the set of mutable vertices of $\Gamma_\ell$. Truncated $q$-characters have been studied in
\cite[Proposition~6.1]{HL10a},
\cite[Proposition~3.10]{HernandezLeclerc2016},
\cite[Theorem~2(ii)]{BritoChari2023},
and \cite[Sections~3.1 and~5.1]{DuanSchiffler2026}.
The following lemma gives a precise support criterion
for truncation to the variables $Y_{i,r}$ with
$r\in J_{\xi_i,\ell}$.
We include a proof for completeness. 

\begin{lemma}\label{lem:truncation}
Let $m$ be a monomial in the submonoid generated by the $Y_{i,r}$,
$i\in I$, $r\in J_{\xi_i,\ell}$, and let
$a\in\mathbb Z_+^{(I\times\mathbb Z)}$. Then $mA^{-a}\in\mathcal Y_\ell$ if
and only if $\operatorname{supp}(a)\subseteq\mathcal R_\ell$. Consequently,
the normalized truncated $q$-character
\begin{equation*}
 Q_m:=m^{-1}\widetilde\chi_q(L(m))
\end{equation*}
is a polynomial in $\mathbb Z_{+}[A_{i,r}^{-1}:(i,r)\in\mathcal R_\ell]$
with constant term $1$, and for all objects $V,V'$ of $\mathcal C_\ell$,
$$\widetilde\chi_q(V\otimes V')=\widetilde\chi_q(V)\,\widetilde\chi_q(V').$$
\end{lemma}

\begin{proof}
For $(i,r)\in\mathcal R_\ell$ write $r=\xi_i+2k-1$ with $1\le k\le\ell$.
Then $Y_{i,r\pm1}\in\{Y_{i,\xi_i+2k-2},Y_{i,\xi_i+2k}\}$, and since
$\xi_j=\xi_i\pm1$ for $j\sim i$, also
$Y_{j,r}\in\{Y_{j,\xi_j+2k-2},Y_{j,\xi_j+2k}\}$. Hence
$A_{i,r}\in\mathcal Y_\ell$. Conversely, let $mA^{-a}\in\mathcal Y_\ell$. If $r+1\equiv\xi_i\pmod 2$,
then $A_{i,r}$ involves only variables $Y^{\pm}_{j,s}$ with $s\equiv\xi_j\pmod 2$;
otherwise it involves only variables with $s\not\equiv\xi_j\pmod 2$. Since the two parity classes involve disjoint sets
of $Y$-variables and the simple-root monomials
$A_{i,r}$ are multiplicatively independent, we obtain
$a_{i,r}=0$ whenever
$r+1\not\equiv\xi_i\pmod 2$.
Suppose there is $(i,r)\in\operatorname{supp}(a)$ with $r>\xi_i+2\ell-1$,
and choose one with $r$ maximal. Then $\nu_{i,r+1}(m)=0$ and
$Y_{i,r+1}\notin\mathcal Y_\ell$. Apart from $A_{i,r}$, the variable
$Y_{i,r+1}$ occurs only in $A_{i,r+2}$ and $A_{j,r+1}$ with $j\sim i$.
However, $r+1>\xi_j+2\ell-1$ because
$\xi_j\le\xi_i+1$, so
$a_{i,r+2}=a_{j,r+1}=0$. Hence the exponent of $Y_{i,r+1}$ in $mA^{-a}$ is
$-a_{i,r}\neq0$, a contradiction. The case $r<\xi_i+1$ is symmetric, using
$Y_{i,r-1}$ and $r$ minimal. The statement on $Q_m$ now follows from \cite[Theorem~4.1]{FrenkelMukhin2001}.
For the last assertion, note that every monomial of
$\chi_q(V\otimes V')$ is a product of a monomial
$m_SA^{-a}$ of $\chi_q(V)$ and a monomial $m_{S'}A^{-b}$ of $\chi_q(V')$,
where $a,b\ge0$ and $L(m_S)$, $L(m_{S'})$ are composition factors of $V$
and $V'$, respectively. Since $m_Sm_{S'}\in\mathcal Y_\ell$ and
$\operatorname{supp}(a+b)=\operatorname{supp}(a)\cup\operatorname{supp}(b)$,
the first part shows that $(m_Sm_{S'})A^{-(a+b)}\in\mathcal Y_\ell$ if and
only if $m_SA^{-a}\in\mathcal Y_\ell$ and $m_{S'}A^{-b}\in\mathcal Y_\ell$. 
\end{proof}

The \emph{root-exponent lattice} is defined by
\[
 N:=\bigoplus_{(i,r)\in\mathcal R_\ell}\mathbb Z\,\varepsilon_{i,r},
 \qquad N_{\mathbb R}:=N\otimes_{\mathbb Z}\mathbb R.
\]
For $a=\sum_{(i,r)\in\mathcal R_\ell}a_{i,r}\varepsilon_{i,r}\in N$ we write as above
$A^{-a}=\prod_{(i,r)\in\mathcal R_\ell}A_{i,r}^{-a_{i,r}}$. By Lemma~\ref{lem:truncation} we can write
$Q_m=\sum_{a\in N}c_aA^{-a}$ with $c_a\in\mathbb Z_+$ and $c_0=1$ and define the \emph{support} and the
\emph{Newton polytope} of $Q_m$ by
\[
  \operatorname{supp}(Q_m):=\{a\in N:c_a\ne0\},
  \qquad
  \operatorname{Newt}(Q_m):=\operatorname{conv}\operatorname{supp}(Q_m)
  \subseteq N_{\mathbb{R}}.
\]

\subsection{Direction spaces and outward normals}\label{subsection24}
We follow the standard polyhedral terminology; see, for example, \cite[Chapters~1--2]{Ziegler1995}. Using the dual basis of
$(\varepsilon_{i,r})$, we identify $N_{\mathbb R}^*\cong N_{\mathbb R}$ whenever convenient, without further comment. Let $P\subseteq N_{\mathbb R}$ be a nonempty convex polytope. For $u\in N_{\mathbb R}^*$, the
\emph{support function} and the \emph{exposed face} of $P$ in direction $u$ are
\[
 h_P(u):=\max_{x\in P}\langle u,x\rangle,
 \qquad
 F_P(u):=\{x\in P:\langle u,x\rangle=h_P(u)\}.
\]
For a nonempty face $F$ of $P$
we define its \emph{direction space}
\begin{equation*}
 \operatorname{dir}(F)
 :=\operatorname{span}_{\mathbb R}\{x-y:x,y\in F\},
\end{equation*}
so that $\dim F=\dim\operatorname{dir}(F)$, and we write
$D_P(u):=\operatorname{dir}(F_P(u))$.
A \emph{facet} of $P$ is a face of dimension $\dim P-1$. Suppose that
$\dim P\ge1$ and that
\[
  P=\{x\in N_{\mathbb R}:\langle u_1,x\rangle\le b_1,\dots,
      \langle u_s,x\rangle\le b_s\},
\]
where none of the inequalities is redundant, and set
$H_i:=\{x\in N_{\mathbb R}:\langle u_i,x\rangle=b_i\}$. Then
$i\mapsto F_i:=P\cap H_i$ is a bijection from
$\{i\in\{1,\dots,s\}:P\not\subseteq H_i\}$ onto the set of facets of $P$.
We call $u\in N_{\mathbb R}^*$ an \emph{outward normal}
of a facet $F$ of $P$ if $F_P(u)=F$.
In particular, $u_i$ is an outward normal of $F_i$. Note that $u_i$ is determined by $F_i$ only up
to a positive scalar and modulo the orthogonal complement of the direction
space of $P$. A nonzero integral vector is called \emph{primitive} if the
greatest common divisor of its coordinates is $1$.
For nonempty polytopes $P_1,\dots,P_s$ we write the Minkowski sum as $P_1+\cdots+P_s:=\{x_1+\cdots+x_s:x_i\in P_i\}.$ 
The standard identity
\begin{equation}
 F_{P_1+\cdots+P_s}(u)=F_{P_1}(u)+\cdots+F_{P_s}(u)
 \label{eq:minkowski-face-identities}
\end{equation}
implies
\begin{equation}
 D_{P_1+\cdots+P_s}(u)
 =D_{P_1}(u)+\cdots+D_{P_s}(u).
 \label{eq:direction-space-minkowski}
\end{equation}


\begin{lemma}\label{lem:exposed-face-rank}
Let $P_1,\dots,P_s\subseteq N_{\mathbb R}$ be nonempty polytopes, let
$P=P_1+\cdots+P_s$, and let $r:=\dim P\ge1$. Then $u\in N_{\mathbb R}^*$ is
an outward normal of a facet of $P$ if and only if
\begin{equation}
 \dim\bigl(D_{P_1}(u)+\cdots+D_{P_s}(u)\bigr)=r-1.
 \label{eq:exposed-face-rank}
\end{equation}
\end{lemma}

\begin{proof}
By \eqref{eq:direction-space-minkowski}, the left-hand side of
\eqref{eq:exposed-face-rank} equals $\dim D_P(u)=\dim F_P(u)$. Hence
\eqref{eq:exposed-face-rank} holds if and only if the face $F_P(u)$ is a
facet of $P$, that is, if and only if $u$ is an outward normal of a facet
of the polytope $P$.
\end{proof}

\subsection{The recursive collections}\label{sec:recursivecollections}
We recursively define finite
collections $\mathcal M^{(d)}$, $d\ge0$, of simple objects in
$\mathcal C_\ell$ following \cite[Section~8]{early2024tropical}. It is conjectured in
\cite[Conjecture~8.5]{early2024tropical} that every object in
$\mathcal M^{(d)}$ is prime for all $d\ge0$, and that every prime
object in $\mathcal C_\ell$ belongs to $\mathcal M^{(d)}$ for some $d\ge0$. \medskip

Let $\mathcal M^{(0)}$ be the collection of all KR modules in
$\mathcal C_\ell$. For $g\in N$ we set
\[
  m_{\rm raw}(g):=\prod_{i\in I}\prod_{k=1}^{\ell}M_{i,k}^{g_{i,k}},
  \qquad\text{where }\ g=\sum_{i\in I}\sum_{k=1}^{\ell}g_{i,k}\,\varepsilon_{i,p_{i,k}-1}.
\]
A \emph{frozen correction} for $g$ is a vector
$a=(a_i)_{i\in I}\in\mathbb Z_+^{I}$ such that
$m_{\rm raw}(g)\prod_{i\in I}M_{i,\ell+1}^{a_i}$ is dominant. Since
$\nu_{i,\xi_i}(m_{\rm raw}(g))=0$ and $M_{i,\ell+1}$ contains each variable
$Y_{i,\xi_i+2b}$, $0\le b\le\ell$, with exponent $1$ and no other
variables, the frozen corrections are exactly the vectors $a$ with
$a_i\ge a_i^{\min}$ for all $i\in I$, where we set
\begin{equation}\label{eq:general-frozen-correction}
  a_i^{\min}=a_i^{\min}(g):=\Bigl(\max_{1\le b\le\ell}
  \bigl\{-\nu_{i,\xi_i+2b}(m_{\rm raw}(g))\bigr\}\Bigr)_+.
\end{equation}
We define the dominant monomial $m(g)$ by
\begin{equation}\label{eq:minimal-dominant-representative}
  m(g):=m_{\rm raw}(g)\prod_{i\in I}M_{i,\ell+1}^{a_i^{\min}}.
\end{equation}
Now let $d\ge0$ and assume that $\mathcal M^{(d)}$ is defined. Set
\begin{equation*}
  P^{(d)}_{}
  :=\sum_{L(m)\in\mathcal M^{(d)}}\operatorname{Newt}(Q_m)  \subseteq N_{\mathbb R}.
\end{equation*}
The polytope $P^{(d)}$ depends on $\mathfrak g$, $\ell$ and $\xi$, which we omit from the notation. We show in Lemma~\ref{lem:full-dimensional} below that
$P^{(d)}_{}$ is a full-dimensional lattice polytope; hence
each facet $F$ has a unique primitive outward normal, which we denote by
$g_F$. We define
\begin{equation*}
  \mathcal M^{(d+1)}
  :=\bigl\{L(m(g_F)):\ F\text{ a facet of }P^{(d)}_{}\bigr\}.
\end{equation*}
The well-definedness of $\mathcal M^{(d+1)}$ and
Lemma~\ref{lem:full-dimensional} are established simultaneously by
induction on $d$. In the remaining part of this subsection we prove the full-dimensionality and discuss an example. 

\begin{lemma}\label{lem:full-dimensional}
The Newton polytope $P^{(d)}$ is a
full-dimensional lattice polytope in $N_{\mathbb{R}}$ for all $d\geq 0$. In particular,
$\dim P^{(d)}_{}=|I|\ell$.
\end{lemma}

\begin{proof}

By Lemma~\ref{lem:truncation}, each $Q_m$ is a polynomial in the
$A_{i,r}^{-1}$, $(i,r)\in\mathcal R_\ell$, with constant term $1$. Hence
$P^{(d)}$ is a lattice polytope contained in
$\sum_{(i,r)\in\mathcal R_\ell}\mathbb R_{\ge0}\,\varepsilon_{i,r}$, and it
contains $0$. If such a polytope contains $\varepsilon_{i,r}$ for all $(i,r)\in\mathcal R_\ell$, then it is full-dimensional, and $-\varepsilon_{i,r}$ is a primitive outward normal of a facet for each $(i,r)\in\mathcal R_\ell$. It is therefore enough to show that each $\varepsilon_{i,r}$, $(i,r)\in\mathcal R_\ell$, lies in $P^{(d)}$. The proof is by induction on $d$. We have $L(Y_{i,p_{i,k+1}})\in\mathcal M^{(0)}$ for $1\le k\le\ell$, and
\[
 Q_{Y_{i,p_{i,k+1}}}=1+A_{i,p_{i,k}-1}^{-1}+\cdots,
\]
since $Y_{i,s}A_{i,s+1}^{-1}$ is a monomial of $\chi_q(L(Y_{i,s}))$ and
$(i,p_{i,k}-1)\in\mathcal R_\ell$. This proves the case $d=0$. Now suppose
that the assertion holds for $P^{(d)}$. Then
$-\varepsilon_{i,p_{i,k}-1}$ is a primitive outward normal of a facet of
$P^{(d)}$ for all $i\in I$ and $1\leq k\leq \ell$. Then,
using \eqref{eq:minimal-dominant-representative}, we obtain
\[
 m(-\varepsilon_{i,p_{i,k}-1})
 =\frac{M_{i,\ell+1}}{M_{i,k}}
 =\prod_{a=0}^{\ell-k}Y_{i,\xi_i+2a}.
\]
This is the highest monomial of a KR module, whose normalized truncated
$q$-character again contains $1$ and $A_{i,p_{i,k}-1}^{-1}$ as summands.
Therefore $\varepsilon_{i,p_{i,k}-1}\in\operatorname{supp}(Q_m)$ for some
$L(m)\in\mathcal M^{(d+1)}$, and the proof is completed by induction.
\end{proof}

A priori, it is not clear whether the recursion stabilizes. We first discuss an example.

\begin{example}\label{ex:ell1}
Let $\ell=1$ and $g=\sum_{i\in I}g_ie_i$, where for
simplicity we write $e_i=\varepsilon_{i,\xi_i+1}$. Then
\[
 m_{\rm raw}(g)=\prod_{i\in I}Y_{i,\xi_i+2}^{g_i},\qquad
 m(g)=\prod_{i\in I}Y_{i,\xi_i+2}^{(g_i)_+}Y_{i,\xi_i}^{(-g_i)_+}.
\]
It is known that the snake module $L(Y_{1,-3}Y_{2,0})$ is a prime
object in $\mathcal{C}_1$ for $\mathfrak{sl}_3(\mathbb{C})$. We consider
the initial seed of the associated cluster algebra given by
Figure~\ref{fig:A2ell1}.
   \begin{figure}[ht]
       \centering
       \begin{tikzpicture}[x=2cm, y=0.8cm]
    \node[draw, rectangle] (-20) at (-2,0) {$L(Y_{1,-3}Y_{1,-1})$};
    \node[draw, rectangle] (00) at (0,0) {$L(Y_{2,-2}Y_{2,0})$};
    \node (02) at (0,2) {$L(Y_{2,0})$};
    \node (-22) at (-2,2) {$L(Y_{1,-1})$};
    \draw[->] (00) -- (02);
    \draw[->] (-22) -- (00);
    \draw[->] (02) -- (-22);
    \draw[->] (-20) -- (-22);
       \end{tikzpicture}
       \caption{An initial seed for $K_0(\mathcal{C}_{1})$, $\mathfrak g=\mathfrak{sl}_3(\mathbb{C})$ and $\xi_i=i-4$.}
       \label{fig:A2ell1}
   \end{figure}
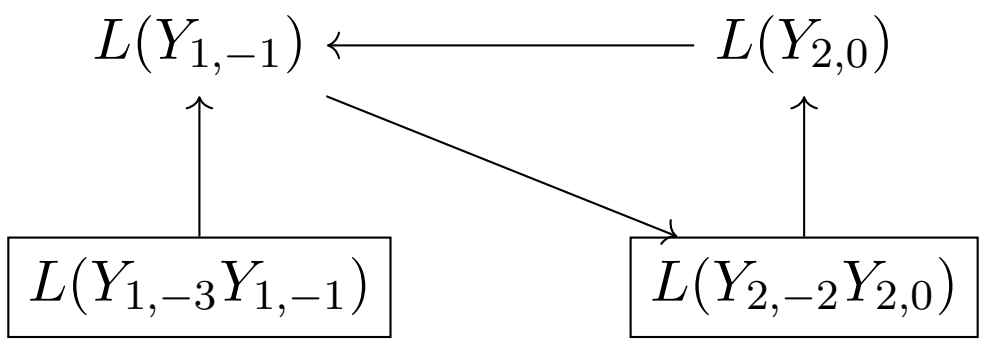
Then we have
\[
 \mathcal M^{(0)}=\{L(Y_{1,-1}),L(Y_{2,0}),L(Y_{2,-2}),L(Y_{1,-3}),
 L(Y_{1,-3}Y_{1,-1}),L(Y_{2,-2}Y_{2,0})\}.
\]
Since the normalized truncated $q$-characters of the modules in the initial
seed are equal to $1$, in order to obtain $P^{(0)}$ we only need
\[
 Q_{Y_{1,-3}}=1+A_{1,-2}^{-1}+A_{1,-2}^{-1}A_{2,-1}^{-1},\qquad
 Q_{Y_{2,-2}}=1+A_{2,-1}^{-1}.
\]
Using the coordinates $(e_1,e_2)$ to identify
$N_{\mathbb R}\cong\mathbb R^2$, we get
\[
 P^{(0)}=\mathrm{conv}\left\{\begin{pmatrix}0\\ 0\end{pmatrix},
 \begin{pmatrix}1\\ 0\end{pmatrix},\begin{pmatrix}0\\ 1\end{pmatrix},
 \begin{pmatrix}1\\ 2\end{pmatrix}\right\}.
\]
For the facet
$F=\mathrm{conv}\left\{\left(\begin{smallmatrix}0\\ 1\end{smallmatrix}\right),
\left(\begin{smallmatrix}1\\ 2\end{smallmatrix}\right)\right\}$
we have $g_F=\left(\begin{smallmatrix}-1\\ 1\end{smallmatrix}\right)$, and
hence the frozen correction
\eqref{eq:minimal-dominant-representative} gives
\[
 m(g_F)=(Y_{1,-1}^{-1}Y_{2,0})(Y_{1,-3}Y_{1,-1})=Y_{1,-3}Y_{2,0}.
\] 
\end{example}

\section{Normal fans, \texorpdfstring{$F$}{F}-polynomials and prime modules in finite cluster type}\label{sec:finite}
In this section we prove one direction of the conjecture of \cite{early2024tropical} for $\mathcal A_\ell$ of finite cluster type. To be more precise, using the
relation between the $g$-vector fan and the Newton polytopes of
$F$-polynomials, we show that every module in $\mathcal M^{(d)}$ is prime
for all $d\ge0$ (Corollary~\ref{cor:finite-facet-prime}) and give a criterion when the recursion stabilizes (Corollary~\ref{cor:finite-stable}). 

\subsection{Truncated \texorpdfstring{$q$}{q}-characters and \texorpdfstring{$F$}{F}-polynomials}
Let $B$ be the exchange matrix of the full subquiver of $\Gamma_\ell$ (see Subsection \ref{subsec:monoidalcategorification}) on the
mutable vertices $(i,p_{i,k})$, $i\in I$, $1\le k\le\ell$. Throughout we use
the convention of \cite{HernandezLeclerc2016} for passing from quivers to
exchange matrices, so that the $\widehat y$-variables of the initial seed of
$\mathcal A_\ell$ are, for $i\in I$ and $1\le k\le\ell$,
\[
 \widehat y_{i,k}=\prod_{(i,p_{i,k})\to w}z_w\prod_{w\to(i,p_{i,k})}z_w^{-1},
\]
where $w$ runs over all (mutable and frozen) vertices of $\Gamma_\ell$. Let
$\mathcal A_\ell^{\mathrm{prin}}$ be the cluster algebra with principal
coefficients at the initial seed with exchange matrix $B$
\cite{FominZelevinsky2007}, with coefficient variables $y_{i,k}$
attached to the vertices $(i,p_{i,k})$. For a non-frozen cluster variable
$x$ of $\mathcal A_\ell$, obtained from the initial seed by a sequence of
mutations, let $x^{\mathrm{prin}}$ be the cluster variable of
$\mathcal A_\ell^{\mathrm{prin}}$ obtained by the same sequence, and let
$F_x\in\mathbb Z[y_{i,k}]$ and $g_x$ be its $F$-polynomial and $g$-vector
\cite{FominZelevinsky2007, Nakajima2011}. By the Laurent phenomenon, $\mathcal A_\ell$ is contained in the Laurent
polynomial ring $\mathbb Z[z_{i,r}^{\pm1}: i\in I,\ r\in J_{\xi_i,\ell}]$.
Let $\varphi_\ell$ be the ring homomorphism from this Laurent polynomial
ring to $\mathcal Y_\ell$ given by $z_{i,p_{i,k}}\mapsto M_{i,k}$,
$i\in I$, $1\le k\le\ell+1$, and denote its restriction to $\mathcal A_\ell$
again by $\varphi_\ell$. This map is injective. We have (see also \cite[Lemma~4.15]{HernandezLeclerc2016})
\begin{equation}\label{eq:finite-coeff-root}
 \varphi_\ell(\widehat y_{i,k})=A_{i,p_{i,k}-1}^{-1}
 =A_{i,\xi_i+2\ell+1-2k}^{-1}.
\end{equation}
The truncated $q$-character of the KR module $W^{(i)}_{k,\xi_i+2\ell}$ is
its highest monomial $M_{i,k}$. Since $\widetilde\chi_q$ is a ring homomorphism, it follows that
$\varphi_\ell=\widetilde\chi_q\circ\iota_\ell$ and hence, by monoidal
categorification, for every cluster variable $x$ of $\mathcal A_\ell$ there
is a unique dominant monomial $m_x$ with
\begin{equation}\label{trinrelx}
 \varphi_\ell(x)=\widetilde\chi_q(L(m_x)).
\end{equation}
We identify both the lattice of $g$-vectors and the exponent lattice of
the $y_{i,k}$ with $N$ by sending the basis vector corresponding to
$(i,p_{i,k})$ to $\varepsilon_{i,p_{i,k}-1}$. The relation between truncated $q$-characters
and $F$-polynomials has been studied in
\cite[Section~7]{HL10a} and
\cite[Proposition~4.16]{HernandezLeclerc2016}.
We record the following identity for the categories
$\mathcal C_\ell$ in our conventions and include
a proof for completeness.

\begin{lemma}\label{lem:finite-qF}
Let $x\in\mathcal{X}$ with
$g$-vector $g_x=(g_{i,k})$. Then
\begin{equation}\label{eq:finite-qF}
  Q_{m_x}=F_x\big|_{y_{i,k}=A_{i,p_{i,k}-1}^{-1}},
\end{equation}
and consequently $\operatorname{Newt}(Q_{m_x})=\operatorname{Newt}(F_x)$. Moreover:
\begin{enumerate}[itemsep=0.5ex, topsep=0.5ex]
\item $m_x=m_{\rm raw}(g_x)\prod_{i\in I}M_{i,\ell+1}^{f_i}$ for some
      $f_i\in\mathbb Z$;
\item $Q_{m_xM^{\rm fr}}=Q_{m_x}$ for every monomial
      $M^{\rm fr}=\prod_{i\in I}M_{i,\ell+1}^{c_i}$ with $c_i\in\mathbb Z_+$.
\end{enumerate}
\end{lemma}
\begin{proof}
For $i\in I$ and $1\le k\le\ell$, let $y^{\rm fr}_{i,k}$ denote the frozen
part of $\widehat y_{i,k}$, i.e.\ the product in the definition of
$\widehat y_{i,k}$ taken only over the frozen vertices $w$. By
\cite[Corollary~6.3]{FominZelevinsky2007} we have
\[
  x=\frac{F_x(\widehat y)}{F_x|_{\mathbb P}(y^{\rm fr})}
    \prod_{i\in I}\prod_{k=1}^{\ell} z_{i,p_{i,k}}^{g_{i,k}},
\]
where $F_x|_{\mathbb P}(y^{\rm fr})$ is the tropical evaluation, a Laurent
monomial in the frozen variables. Applying $\varphi_\ell$ and using
\eqref{trinrelx} and \eqref{eq:finite-coeff-root} gives
\[
  \widetilde\chi_q(L(m_x))=\mu_x\cdot
  F_x\big|_{y_{i,k}=A_{i,p_{i,k}-1}^{-1}},
  \qquad
  \mu_x:=\frac{m_{\rm raw}(g_x)}
  {\varphi_\ell\bigl(F_x|_{\mathbb P}(y^{\rm fr})\bigr)}.
\]
By \cite[Theorem~1.7]{DWZ10}, the $F$-polynomial $F_x$ has constant
term~$1$. Together with Lemma~\ref{lem:truncation}, we obtain
\[
  m_x\Bigl(1+\sum_{a\neq0}c_aA^{-a}\Bigr)=\widetilde\chi_q(L(m_x))
  =\mu_x\Bigl(1+\sum_{b\neq0}d_bA^{-b}\Bigr)
\]
with $a,b\in\mathbb Z_+^{\mathcal R_\ell}$. Since the $A_{i,r}$ are
multiplicatively independent, the monomials $\mu_xA^{-b}$ are pairwise
distinct, so $\mu_x$ occurs with coefficient $1$ on the right and hence on
the left, i.e.\ $\mu_x=m_xA^{-a}$ for some $a\ge0$. By symmetry,
$m_x=\mu_xA^{-b}$ for some $b\ge0$. Hence $A^{-(a+b)}=1$, so $a=b=0$ and
$\mu_x=m_x$, which proves \eqref{eq:finite-qF}. Since $\varphi_\ell(z_{i,\xi_i})=M_{i,\ell+1}$, the denominator
$\varphi_\ell\bigl(F_x|_{\mathbb P}(y^{\rm fr})\bigr)$ is a Laurent
monomial in the $M_{i,\ell+1}$, so $m_x=\mu_x$ gives part (1). Since the
substitution $y_{i,k}\mapsto A^{-1}_{i,p_{i,k}-1}$ maps distinct monomials
to distinct monomials, it preserves the support, and the Newton polytopes
agree under the identification discussed preceding the lemma. For the last claim, write $M^{\rm fr}=\prod_{i\in I}M_{i,\ell+1}^{c_i}$ and
$z^c:=\prod_{i\in I}z_{i,\xi_i}^{c_i}$. Since frozen variables belong to
every extended cluster, $xz^c$ is an extended cluster monomial. Hence, by
Subsection~\ref{subsec:monoidalcategorification},
$\varphi_\ell(xz^c)=\widetilde\chi_q(L(m_x))\,M^{\rm fr}$ is the truncated
$q$-character of a simple module, which must be $L(m_xM^{\rm fr})$. Thus
$Q_{m_xM^{\rm fr}}=Q_{m_x}$.
\end{proof}
\begin{remark}\label{rem:frozen-rexponents}
The exponents $f_i$ in Lemma~\ref{lem:finite-qF}(1) can be made more explicit. For $i\in I$ let $\beta_i\in N$ be the vector whose coefficient of $\varepsilon_{j,p_{j,k}-1}$ is minus the exponent of the frozen variable $z_{i,\xi_i}$ in $\widehat y_{j,k}$. Evaluating the tropical sum $F_x|_{\mathbb P}(y^{\rm fr})$ in the proof of Lemma~\ref{lem:finite-qF}(1) gives
\[f_i=h_{\operatorname{Newt}(F_x)}(\beta_i),\ \ i\in I.\]
By the definition of $\Gamma_{\ell}$, the only arrows between $(i,\xi_i)$ and mutable vertices are $(i,\xi_i)\to (i,p_{i,\ell})$ and $(j,p_{j,\ell})\to (i,\xi_i)$ for $j\sim i$ with $\xi_j=\xi_i-1$. Hence 
\[\beta_i=\varepsilon_{i,\xi_i+1}-\sum_{j\sim i,\ \xi_j=\xi_i-1}\varepsilon_{j,\xi_j+1},\ \ i\in I.\]
Note that Lemma~\ref{lem:finite-qF} does not use the assumption that $\mathcal A_{\ell}$ is of finite cluster type; in Section~\ref{sec:beyond} we use it in this generality.
\end{remark}
\subsection{Normal fans and prime simple modules}
From now on until the end of this section, we assume that $\mathcal A_\ell$ is of finite cluster type. We consider
$g$-vectors with respect to the initial seed of $\mathcal A_\ell$. For
each seed $t$, the $g$-vectors of the (non-frozen) cluster variables of $t$ form a
$\mathbb Z$-basis \cite[Theorem~1.7]{DWZ10} and hence span a simplicial
cone $C_t$. These cones and their faces form a complete fan $\Sigma_g$ in
$N^*_{\mathbb R}$, the \emph{$g$-vector fan} (see, e.g.,
\cite{PadrolPaluPilaudPlamondon2023}). Its rays are spanned by the
$g$-vectors of the (non-frozen) cluster variables, and its maximal cones
correspond to the clusters. Recall that for a polytope $P\subseteq N_{\mathbb R}$, the cones
\[
  \mathcal N_F(P):=\{u\in N_{\mathbb R}^*:\ F\subseteq F_P(u)\},
\]
where $F$ runs over the nonempty faces of $P$, form a complete fan, the
\emph{outer normal fan} of $P$; if $P$ is full-dimensional, its rays are
spanned by the outward normals of the facets of $P$. For acyclic initial
seeds, it follows from \cite{BazierMatteEtAl2024} that the Minkowski sum of
the Newton polytopes of the $F$-polynomials of all cluster variables is a
generalized associahedron, i.e.\ a polytope whose outer normal fan is
$\Sigma_g$. This was extended to arbitrary initial seeds of simply-laced
finite type in \cite{BazierMatteThesis2020}; see also
\cite{PadrolPaluPilaudPlamondon2023}. 

Note that if $P$ is full-dimensional with outer normal fan $\Sigma_g$, then
the rays of $\Sigma_g$ are precisely the half-lines spanned by the outward
normals of the facets of $P$. Since these rays are the half-lines
$\mathbb R_{\ge0}\,g_x$, $x\in\mathcal{X}$, and
$g$-vectors are primitive \cite[Theorem~1.7]{DWZ10}, the primitive outward
normals of the facets of $P$ are exactly the $g$-vectors of the (non-frozen)
cluster variables.\medskip 

For a subset $\mathcal S\subseteq \mathcal{X}$, we set
\[
  P_{\mathcal S}=\sum_{x\in\mathcal S}\operatorname{Newt}(F_x).
\]

\begin{theorem}\label{thm:finite-fan}
Assume that $\mathcal A_\ell$ is of finite cluster type and $\mathcal S\subseteq \mathcal{X}$. Then
\begin{enumerate}[itemsep=0.5ex, topsep=0.5ex]
\item If $\mathcal S=\mathcal X$, then
      $P_{\mathcal S}$ is full-dimensional and its outer normal fan is
      $\Sigma_g$.
\item If $P_{\mathcal S}$ is full-dimensional, then every primitive outward
      facet normal of $P_{\mathcal S}$ is the $g$-vector of a (non-frozen) cluster
      variable.
\end{enumerate}
\end{theorem}

\begin{proof} \underline{Part (1):} By the results recalled above, the outer normal fan
of $P_{\mathcal{X}}$ is $\Sigma_g$ and hence $P_{\mathcal{X}}$ is full-dimensional. We give a short
proof of the full-dimensionality for completeness. The normal cone
$\mathcal N_{P_{\mathcal{X}}}(P_{\mathcal{X}})$ of $P_{\mathcal{X}}$ at the face $P_{\mathcal{X}}$ itself, namely
$\mathcal N_{P_{\mathcal{X}}}(P_{\mathcal{X}})=\{u\in N_{\mathbb R}^*: u \text{ is constant on }
P_{\mathcal{X}}\}$, is contained in every cone of this fan, which means
$\mathcal N_{P_{\mathcal{X}}}(P_{\mathcal{X}})\subseteq\mathcal N_F(P_{\mathcal{X}})$ for each nonempty face
$F$ of $P_{\mathcal{X}}$. In particular, it is contained in the cone $\{0\}$ of
$\Sigma_g$. Hence every $u\neq0$ is non-constant on $P_{\mathcal{X}}$, and thus $P_{\mathcal{X}}$
is full-dimensional: otherwise $\operatorname{dir}(P_{\mathcal{X}})$ would be a proper
subspace of $N_{\mathbb R}$, and any nonzero $u\in N_{\mathbb R}^*$
vanishing on $\operatorname{dir}(P_{\mathcal{X}})$ would satisfy $\langle u,p-q\rangle=0$ for all $p,q\in P_{\mathcal{X}}$.\medskip


\underline{Part (2):} Assume that $P_{\mathcal S}$ is full-dimensional, let
$G$ be a facet of $P_{\mathcal S}$, and let $u$ be its primitive outward
normal, so that $G=F_{P_{\mathcal S}}(u)$; it exists since
$P_{\mathcal S}$ is a full-dimensional lattice polytope. By
\eqref{eq:minkowski-face-identities}, we have
\[
  F_{P_{\mathcal{X}}}(u)=F_{P_{\mathcal S}}(u)+F_{P_{\mathcal{X}\setminus\mathcal S}}(u)=G+F_{P_{\mathcal{X}\setminus\mathcal S}}(u).
\]
Hence $\dim F_{P_{\mathcal{X}}}(u)\ge\dim G=\dim N_{\mathbb R}-1$. On the other hand,
$P_{\mathcal{X}}$ is full-dimensional and $u\neq0$, so $u$ is not constant on $P_{\mathcal{X}}$ (see the proof of Part (1)), which gives $F_{P_{\mathcal{X}}}(u)\neq P_{\mathcal{X}}$. Thus
$F_{P_{\mathcal{X}}}(u)$ is a facet of $P_{\mathcal{X}}$ with primitive outward normal $u$. Since
the outer normal fan of $P_{\mathcal{X}}$ is $\Sigma_g$ by Part (1), the discussion
preceding the theorem shows that $u$ is the $g$-vector of a cluster
variable.
\end{proof}

The following consequence of the monoidal categorification and the cluster-monomial basis theorem is well known; we include the short argument for the reader's convenience.
\begin{proposition}\label{prop:finite-primes}
Assume that $\mathcal A_\ell$ is of finite cluster type. Then every simple
module in $\mathcal C_\ell$ corresponds to an extended cluster monomial 
of $\mathcal A_\ell$, and the prime simple modules in $\mathcal C_\ell$ are
precisely the simple modules corresponding to the cluster variables of
$\mathcal A_\ell$. 
\end{proposition}
\begin{proof}
By Subsection~\ref{subsec:monoidalcategorification}, the isomorphism
$\iota_\ell:\mathcal A_\ell\to K_0(\mathcal C_\ell)$ sends extended
cluster monomials to classes of simple modules and cluster variables to
classes of prime simple modules. Since $\mathcal A_\ell$ is of finite cluster type,
the extended cluster monomials form a $\mathbb Z$-basis of $\mathcal A_\ell$
\cite[Corollary~3]{CalderoKeller2008},
\cite[Theorem~4.3.1]{IltenNajeraTreffinger2025}. Since $\mathcal C_\ell$ is
a finite-length category, the classes of simple modules form a
$\mathbb Z$-basis of $K_0(\mathcal C_\ell)$. Thus $\iota_\ell$ maps one
$\mathbb Z$-basis into another, so the two coincide. Now let $S$ be a nontrivial simple module, and let $y\neq 1$ be the extended cluster monomial with $[S]=\iota_\ell(y)$. If $y$ is a
cluster variable, then $S$ is prime. Otherwise
$y=y_1y_2$ for nonconstant extended cluster monomials $y_1,y_2$ of the same
extended cluster. Let $S_1,S_2$ be the simple modules with
$[S_i]=\iota_\ell(y_i)$; they are nontrivial since $y_i\neq1$. Then
$[S_1\otimes S_2]=\iota_\ell(y_1)\cdot \iota_\ell(y_2)=[S]$. Since the class of
a module in $K_0(\mathcal C_\ell)$ records its composition factors,
$S_1\otimes S_2$ has the single composition factor $S$, so
$S\cong S_1\otimes S_2$ and $S$ is not prime.
\end{proof}
We define
\begin{equation}\label{eq:S-recursion}
\begin{aligned}
  \mathcal S_0&:=\{x\in\mathcal X:\ L(m_x)\text{ is a KR module}\},\\
  \mathcal S_{d+1}&:=\{x\in\mathcal X:\ g_x\text{ is an outward normal of a
  facet of }P_{\mathcal S_d}\},\qquad d\ge0.
\end{aligned}
\end{equation}

\begin{theorem}\label{thm:recursion-cluster}
Assume that $\mathcal A_\ell$ is of finite cluster type.  
\begin{enumerate}[itemsep=0.5ex, topsep=0.5ex]
\item We have $m(g_x)=m_x$ for every $x\in\mathcal{X}$
\item $P^{(d)}=P_{\mathcal S_d}$ for all $d\ge0$
\item $\mathcal M^{(d)}=\{L(m_x):x\in\mathcal S_d\}$ for all $d\ge1$; in
      particular, $|\mathcal M^{(d)}|=|\mathcal S_d|$
\item For $d\ge0$, a non-zero vector $u\in N^*$ is an outward facet normal of $P_{\mathcal S_d}$ if and only if
      \[
        \dim\Bigl(\sum_{y\in\mathcal T}D_{\operatorname{Newt}(F_y)}(u)\Bigr)
        \geq |I|\ell-1
      \]
      for some $\mathcal{T}\subseteq \mathcal{S}_d$.
\end{enumerate}
\end{theorem}
\begin{proof}
We first show that $m(g_x)=m_x$ for every $x\in\mathcal{X}$. By Lemma~\ref{lem:finite-qF}(1), and by definition we have
$$m_x=m_{\mathrm{raw}}(g_x)\prod_{i\in I}M_{i,\ell+1}^{f_i}\ \text{ for some
$f_i\in\mathbb Z$},\ \ m(g_x)=m_{\mathrm{raw}}(g_x)\prod_{i\in I}M_{i,\ell+1}^{a_i^{\min}}$$
with
$a_i^{\min}$ as in \eqref{eq:general-frozen-correction}. Since $m_x$ is
dominant, $f_i\ge a_i^{\min}$ and thus
$$m_x=m(g_x)M^{\rm fr},\ \ M^{\rm fr}:=\prod_{i\in I}M_{i,\ell+1}^{f_i-a_i^{\min}}.$$
By Proposition~\ref{prop:finite-primes}, $L(m(g_x))$ corresponds to an
extended cluster monomial; multiplying it by frozen variables gives again
an extended cluster monomial, so $L(m(g_x))\otimes L(M^{\rm fr})$ is simple
with highest monomial $m_x$, i.e.\
$L(m_x)\cong L(m(g_x))\otimes L(M^{\rm fr})$. Since $L(m_x)$ is prime by
Proposition~\ref{prop:finite-primes} and $L(m(g_x))$ is nontrivial because
$g_x\neq0$, we get $M^{\rm fr}=1$. Hence $m(g_x)=m_x$, which proves the claim.
We now prove (2) and (3) by induction on $d$. Note that each Kirillov--Reshetikhin module is prime \cite{qin2017triangular}  and hence, by
Proposition~\ref{prop:finite-primes}, isomorphic to $L(m_x)$ for a cluster
variable $x$. If $x$ is frozen, then $\widetilde\chi_q(L(m_x))=m_x$, so
$\operatorname{Newt}(Q_{m_x})=\{0\}$. Together with
Lemma~\ref{lem:finite-qF}, this gives
\[
  P^{(0)}=\sum_{L(m)\in\mathcal M^{(0)}}\operatorname{Newt}(Q_m)
  =\sum_{x\in\mathcal S_0}\operatorname{Newt}(F_x)=P_{\mathcal S_0}.
\]
Now assume that $P^{(d)}=P_{\mathcal S_d}$ for some $d\ge0$. By
Lemma~\ref{lem:full-dimensional}, $P^{(d)}$ is full-dimensional. Hence
Theorem~\ref{thm:finite-fan}(2) implies that the primitive outward normal $g_F$ of every facet $F$ of $P^{(d)}$ equals $g_x$ for some $x\in\mathcal{X}$ and then $x\in\mathcal S_{d+1}$. Conversely, if
$x\in\mathcal S_{d+1}$, then $g_x$ is an outward normal of a facet $F$ of
$P^{(d)}$, and since $g_x$ is primitive \cite[Theorem~1.7]{DWZ10}, we have
$g_x=g_F$. Using $m(g_x)=m_x$, we obtain
\[
  \mathcal M^{(d+1)}=\{L(m(g_F)): F\text{ a facet of }P^{(d)}\}
  =\{L(m_x):x\in\mathcal S_{d+1}\},
\]
and hence Lemma~\ref{lem:finite-qF} again implies
$P^{(d+1)}=\sum_{x\in\mathcal S_{d+1}}\operatorname{Newt}(F_x)
=P_{\mathcal S_{d+1}}$. Since $x$ is determined by $L(m_x)$, we also get
$|\mathcal M^{(d)}|=|\mathcal S_d|$ for $d\ge1$. From (2) and Lemma~\ref{lem:full-dimensional}, $P_{\mathcal S_d}$ is
full-dimensional implying $\dim D_{P_{\mathcal S_d}}(u)\leq |I|\ell-1$ (since $u\neq 0$). From \eqref{eq:direction-space-minkowski} we obtain
$$\sum_{y\in\mathcal T}D_{\operatorname{Newt}(F_y)}(u)\subseteq
D_{P_{\mathcal S_d}}(u)$$ for every $\mathcal T\subseteq\mathcal S_d$. Thus part (4) follows from Lemma~\ref{lem:exposed-face-rank}.
\end{proof}

\begin{corollary}\label{cor:finite-facet-prime}
Assume that $\mathcal A_\ell$ is of finite cluster type. Then for every
$d\ge0$, every module in $\mathcal M^{(d)}$ is isomorphic to $L(m_x)$ for a
cluster variable $x$ of $\mathcal A_\ell$. In particular, all modules in
$\mathcal M^{(d)}$ are prime objects.
\end{corollary}

\begin{proof}
For $d=0$, the claim is clear. For $d\ge1$, the first assertion is
Theorem~\ref{thm:recursion-cluster}(3) and the last assertion follows from
Proposition~\ref{prop:finite-primes}.
\end{proof}

\begin{corollary}\label{cor:finite-stable}
Assume that $\mathcal A_\ell$ is of finite cluster type. If
$\mathcal S_d=\mathcal X$ for some $d\ge0$, then $\mathcal S_{d'}=\mathcal X$
for all $d'\ge d$. In particular,
$\mathcal M^{(d')}=\{L(m_x):x\in\mathcal X\}$ for all $d'\ge\max\{d,1\}$.
\end{corollary}
\begin{proof}
By Theorem~\ref{thm:finite-fan}(1), the outer normal fan of
$P_{\mathcal X}$ is $\Sigma_g$. Hence by the discussion preceding that
theorem, every $g$-vector is an outward normal of a facet of
$P_{\mathcal X}$, so $\mathcal S_d=\mathcal X$ implies
$\mathcal S_{d+1}=\mathcal X$. The first claim follows by induction, and the
second by Theorem~\ref{thm:recursion-cluster}(3).
\end{proof}

\section{Realizing cluster \texorpdfstring{$g$}{g}-vectors as primitive outward facet normals}\label{sec:facet-realization}
If $\mathcal A_\ell$ is of finite cluster type, we have shown so far
that every module in $\mathcal M^{(d)}$ is prime (see Corollary~\ref{cor:finite-facet-prime}), and stated a criterion when the recursive collection stabilizes (see Corollary~\ref{cor:finite-stable}). It remains to prove the converse: every prime module in $\mathcal C_\ell$ belongs to $\mathcal M^{(d)}$ for some $d\ge0$. By Proposition~\ref{prop:finite-primes}, the prime modules are exactly the
modules $L(m_x)$ for cluster variables $x$, and the frozen ones lie in
$\mathcal M^{(0)}$. Let $\mathcal S_d$, $d\ge0$, be as in
\eqref{eq:S-recursion}. Since $\mathcal M^{(0)}$ contains all
Kirillov--Reshetikhin modules, Theorem~\ref{thm:recursion-cluster}(3) shows
that it suffices to prove
\[
  \bigcup_{d\ge0}\mathcal S_d=\mathcal X.
\]
In fact, we will show that the $g$-vector of every $x\in\mathcal X$ occurs
as a primitive outward facet normal of $P^{(d)}$ for some $d\ge0$. The rest of this section is devoted to proving this. The proof is
elementary for $\mathfrak g$ of type $A_1$, representation-theoretic (torsion-free classes, Ext-injective
objects and perpendicular categories) for $\ell=1$, and computational in the remaining cases.\medskip

Recall the list of the finite-cluster-type cases of $\mathcal C_\ell$ from the introduction.

\subsection{The pairs \texorpdfstring{$(\mathfrak g,1)$}{(g,1)}}\label{subsec:ell1}
Throughout this subsection let $\mathfrak g$ be of type $A_n$, $D_n$ or $E_n$, where $n=|I|$, let $\ell=1$, and $\xi$ be a height function. We use the notation
\[
  U_i=Y_{i,\xi_i+2},\qquad L_i=Y_{i,\xi_i},\qquad e_i=\varepsilon_{i,\xi_i+1}
  \qquad(i\in I),
\]
and identify $N=\bigoplus_{i\in I}\mathbb Z e_i$ with $\mathbb Z^I$; then
$\langle\cdot,\cdot\rangle$ is the standard pairing. Recall that
$\Gamma_1^\circ$ has vertex set $I$ and an arrow $j\to k$ if and only if
$j\sim k$ and $\xi_k=\xi_j-1$. 

\subsubsection{Quiver representations}\label{subsubsection411}
Let $\Lambda=\mathbb C\Gamma_1^\circ$ be the path algebra of $\Gamma_1^\circ$ and let $\operatorname{mod}\Lambda$ be the category of finite-dimensional
$\Lambda$-modules. We write $\operatorname{hom}(V,V')$ and
$\operatorname{ext}(V,V')$ for the dimensions of $\operatorname{Hom}(V,V')$ and
$\operatorname{Ext}^1(V,V')$, $\tau$ for the Auslander--Reiten translation, and $P(k)$, $I(k)$, $S(k)$ for the
indecomposable projective, the indecomposable injective and the simple
representation at $k\in I$. We set
\[
 \underline{\dim}\,V:=\sum_{t\in I}\dim(V_t)\,e_t\in\mathbb Z^I,
 \qquad
 \langle b,c\rangle_{\Gamma}:=\sum_{t\in I}b_tc_t-\sum_{j\to k}b_jc_k
 \quad(b,c\in\mathbb Z^I)
\]
which is the Euler form of
$\Gamma_1^\circ$.  For all representations $V,V'$ we have
$$\langle\underline{\dim}\,V,\underline{\dim}\,V'\rangle_\Gamma=\operatorname{hom}(V,V')-\operatorname{ext}(V,V'),\ \ \operatorname{ext}(V,V')= \operatorname{hom}(\tau^{-1}V',V)= \operatorname{hom}(V',\tau V).$$    
The map $V\mapsto \underline{\dim}\,V$ induces a bijection between the isomorphism classes of indecomposable representations and $\Phi^+$; we denote by $M(\alpha)$ the indecomposable representation with $\underline{\dim}\,M(\alpha)=\alpha$. Moreover, for $V$ indecomposable \begin{equation}\label{exc}\operatorname{Hom}(V,V)\cong \mathbb{C},\ \ \operatorname{Ext}^1(V,V)=0,\end{equation} 
and Dynkin quivers are representation-directed, that is, there is a partial ordering $\preceq$ on $\Phi^+$ such that
$$\operatorname{Hom}(M(\alpha),M(\alpha'))\neq 0 \implies \alpha\preceq \alpha',\ \ \operatorname{Ext}^1(M(\alpha),M(\alpha'))\neq 0 \implies \alpha'\preceq \alpha$$
Consequently, at most one of $\operatorname{Hom}(V,V')$ and $\operatorname{Ext}^1(V,V')$ is nonzero for indecomposable $V,V'$. Following \cite{AdachiIyamaReiten2014}, we define a \emph{torsion-free class} to be a full subcategory $\mathcal{E}$ of the category of finite-dimensional representations which is closed under subrepresentations and extensions; hence also under direct sums and direct summands. An object $X$ of $\mathcal{E}$ is called Ext-\emph{injective}, if $\operatorname{Ext}^1(\mathcal{E},X)=0$.

\begin{lemma}\label{lem:torsionfree}
Let $\mathcal{E}$ be a torsion-free class (containing the zero module) and let $X$ be an object of $\mathcal{E}$. Then $X$ is isomorphic to a subrepresentation of a finite direct sum of indecomposable Ext-injective objects of $\mathcal{E}$.
\end{lemma}
\begin{proof}
Let $^{\perp}\mathcal{E}=\{Y\in \operatorname{mod}\Lambda: \operatorname{Hom}(Y,\mathcal{E})=0\}$ and define $\mathcal{E}^{\perp}$ similarly. Then $(^{\perp}\mathcal{E},\mathcal{E})$ is a torsion-pair since $(^{\perp}\mathcal{E})^{\perp}=\mathcal{E}$ (see \cite[Section 1]{AdachiIyamaReiten2014} for the precise definitions). To see this, let $X\in (^{\perp}\mathcal{E})^{\perp}$ and $X'\subseteq X$ minimal with $X/X'\in\mathcal{E}$. This exists, since $\mathcal{E}$ is closed under submodules and direct sums and thus $X/X_1,X/X_2\in \mathcal{E}$ implies $X/(X_1\cap X_2)\in \mathcal{E}$. Then $X'\in (^{\perp}\mathcal{E})$, since otherwise a non-zero map $\varphi: X'\rightarrow E$ with $E\in\mathcal{E}$ would give a short exact sequence
$$0\to X'/\operatorname{Ker}(\varphi)\to X/\operatorname{Ker}(\varphi)\to X/X'\to 0$$
and thus $X/\operatorname{Ker}(\varphi)\in \mathcal{E}$, contradicting the minimality. Therefore, the inclusion $X'\to X$ is zero and we have $X\in \mathcal{E}.$ In Dynkin types, there are only finitely many indecomposable representations and $\mathcal{E}$ is functorially finite (see \cite{AuslanderSmalo1981} for the definition). Hence we can apply \cite[Proposition 1.1]{AdachiIyamaReiten2014} and obtain that $X$ is isomorphic to a submodule of a finite direct sum of copies of $I(\mathcal{E})$, where $I(\mathcal{E})$ is the direct sum of one copy of each of the indecomposable Ext-injective objects in $\mathcal{E}$ up to isomorphism. This shows the lemma.
\end{proof}
We can also consider perpendicular categories for an indecomposable
representation $M$:
\[
 {}^{\perp_{0,1}}M=\{Y\in\operatorname{mod}\Lambda:
 \operatorname{Hom}(Y,M)=0=\operatorname{Ext}^1(Y,M)\}.
\]
These categories are closed under kernels, cokernels and extensions. By
\eqref{exc}, $M$ is exceptional in the sense of
\cite[Section~4]{HuberyKrause2016}, i.e.\ $(M)$ is an exceptional sequence of
length one. Hence, by \cite[Theorem~A.4]{HuberyKrause2016}, the category
${}^{\perp_{0,1}}M$ is equivalent to $\operatorname{mod}B$ for a
finite-dimensional hereditary $\mathbb C$-algebra $B$ with exactly $n-1$
simple modules. As ${}^{\perp_{0,1}}M$ has only finitely many indecomposable
objects, it is thus equivalent to the category of finite-dimensional
representations of a quiver with $n-1$ vertices whose connected components
are Dynkin quivers (see \cite[Sections~I.6, VII.1, VII.5]{AssemSimsonSkowronski2006}).
\begin{example}
Consider the quiver $1\to2\to3$ of type $A_3$ with AR-quiver
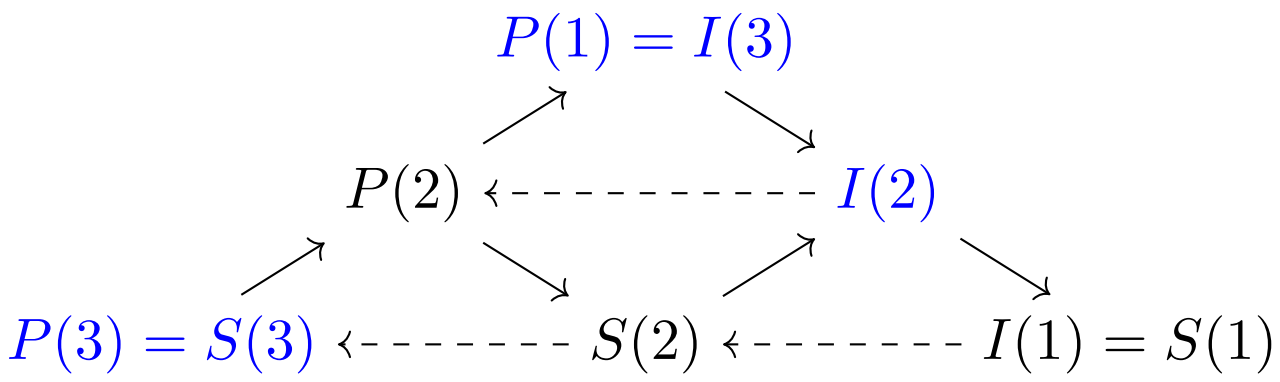
\begin{center}
\begin{figure}[ht]
  \begin{tikzpicture}[x=1.6cm, y=1cm]
    \node (a) at (0,0) {{\color{blue}$P(3)=S(3)$}};
    \node (b) at (1,1) {$P(2)$};
    \node (c) at (2,2) {{\color{blue}$P(1)=I(3)$}};
    \node (d) at (2,0) {$S(2)$};
    \node (e) at (3,1) {{\color{blue}$I(2)$}};
    \node (f) at (4,0) {$I(1)=S(1)$};
    \draw[->] (a) -- (b);
    \draw[->] (b) -- (c);
    \draw[->] (b) -- (d);
    \draw[->] (c) -- (e);
    \draw[->] (d) -- (e);
    \draw[->] (e) -- (f);
    \draw[->, dashed] (d) -- (a);
    \draw[->, dashed] (e) -- (b);
    \draw[->, dashed] (f) -- (d);
  \end{tikzpicture}
\end{figure}
\end{center}
Then, the indecomposable objects in  ${}^{\perp_{0,1}}S(2)$ are highlighted in blue and its simple objects are $S(3)$ and $I(2)$ (note that $I(2)$ is not simple in $\operatorname{mod}\Lambda$).
\end{example}

\subsubsection{Cluster variables and representations} Let $\gamma\colon\mathbb Z^I\to\mathbb Z^I$ be the linear map defined by
\begin{equation}\label{eq:gamma}
 \gamma(b)=-\sum_{t\in I}b_te_t+\sum_{j\to k}b_k\,e_j .
\end{equation}
For a representation $V$ we write $\mathrm{Gr}_\beta(V)$ for the quiver
Grassmannian of subrepresentations of $V$ with dimension vector $\beta$, and
$\chi$ for the Euler characteristic. For $k\in I$ we abbreviate
$z_k:=z_{k,\xi_k+2}$; then $g_{z_k}=e_k$ and $F_{z_k}=1$. For a representation $V$ we define
$$\Delta(V):=\operatorname{conv}\{\underline{\dim}\,V': V'\subseteq V \ \text{ subrepresentation}\}.$$
The bijection in (1) of the following lemma is due to \cite[Theorem~3.4]{CalderoChapoton2006}, and the formulas for $g_{x_M}$ and $F_{x_M}$ follow from \cite{DWZ10}. For the reader's convenience we deduce all of (1) from \cite{DWZ10} and \cite{FominZelevinsky2003}.
\begin{lemma}\label{lem:finite-thin}
\begin{enumerate}[itemsep=0.5ex, topsep=0.5ex]
\item There is a bijection $M\mapsto x_M$ from the set of isomorphism classes
      of indecomposable representations of $\Gamma_1^\circ$ to the set of
      non-initial cluster variables in $\mathcal X$ such that
\begin{equation}\label{eq:F-quiver-grassmannian}
       g_{x_M}=\gamma(\underline{\dim}\,M),\ \ F_{x_M}=\sum_{\beta\in\mathbb Z_+^I}
       \chi\big(\mathrm{Gr}_\beta(M)\big)\prod_{t\in I}y_{t,1}^{\beta_t}.
      \end{equation}
\item We have $\operatorname{Newt}(F_{x_M})=\Delta(M)$ for all indecomposable $M$, and $\Delta(V\oplus V')=\Delta(V)+\Delta(V')$ for all representations
$V,V'$.
\item We have $\langle g_{x_M},\underline{\dim}\,V\rangle
      =\operatorname{ext}(V,M)-\operatorname{hom}(V,M)$ for every
      indecomposable $M$ and every representation $V$.
\item For every $k\in I$ we have $\gamma(\underline{\dim}\,I(k))=-e_k$.
\end{enumerate}
\end{lemma}

\begin{proof}
\emph{For (1):} By \cite[Theorem~5.1]{DWZ10} together with
\cite[(1.6), (1.13)]{DWZ10}, for every non-initial $x\in\mathcal X$ there is
an indecomposable representation $M$ such that
$g_x=\gamma(\underline{\dim}\,M)$ and $F_x$ is given by
\eqref{eq:F-quiver-grassmannian}; the potential is zero, since
$\Gamma_1^\circ$ is acyclic, and the decoration vanishes, since $x$ is not
initial. The assignment $x\mapsto M$ is injective, since different cluster
variables have different $g$-vectors. By Gabriel's theorem there are exactly
$|\Phi^+|$ isomorphism classes of indecomposable representations, and there
are exactly $|\Phi^+|$ non-initial cluster variables in $\mathcal X$
\cite{FominZelevinsky2003}. Hence the assignment is a bijection, and we write
$x_M$ for the cluster variable corresponding to $M$.\medskip

\emph{For (2):} Since $\chi(\emptyset)=0$, every $\beta$ in the support of
\eqref{eq:F-quiver-grassmannian} is the dimension vector of a
subrepresentation, so $\operatorname{Newt}(F_{x_M})\subseteq\Delta(M)$.
Conversely, let $v$ be a vertex of $\Delta(M)$ and choose $u$ such that 
$F_{\Delta(M)}(u)=\{v\}$. If $V',V''\subseteq M$ are subrepresentations of dimension vector $v$, then $V'+V''$ and $V'\cap V''$ are also subrepresentations with:
$$\underline{\dim}(V'+V'')+\underline{\dim}(V'\cap V'')=2v,\ \ \langle u,\underline{\dim}(V'+V'')\rangle\le\langle u,v\rangle,\ \ \langle u,\underline{\dim}(V'\cap V'')\rangle\le\langle u,v\rangle.$$ So both
inequalities are equalities and hence $V'=V'\cap V''=V''$. Thus $\mathrm{Gr}_v(M)$ is a point, its coefficient in \eqref{eq:F-quiver-grassmannian} is $1$, and $v\in\operatorname{Newt}(F_{x_M})$. For the second claim, if $V_1\subseteq V$ and $V_1'\subseteq V'$, then
$V_1\oplus V_1'\subseteq V\oplus V'$. Conversely, if $V_1\subseteq V\oplus V'$
and $\pi'$ denotes the projection onto $V'$, then $V_1\cap (V\oplus 0)$ is the kernel of
$\pi'|_{V_1}$, so
$\underline{\dim}\,V_1=\underline{\dim}(V_1\cap (V\oplus 0))+\underline{\dim}\,\pi'(V_1)
\in\Delta(V)+\Delta(V')$.\medskip

\emph{For (3):} From the definition we get
$\langle\gamma(c),b\rangle=-\langle b,c\rangle_\Gamma$ for all
$b,c\in\mathbb Z^I$. Hence, by part (1):
$$\langle g_{x_M},\underline{\dim}\,V\rangle
=-\langle\underline{\dim}\,V,\underline{\dim}\,M\rangle_\Gamma
=\operatorname{ext}(V,M)-\operatorname{hom}(V,M).$$\medskip

\emph{For (4):} Let $K_k$ be the set of all $t\in I$ with an oriented path
$t\to\cdots\to k$. Since the underlying graph is a tree, this path is unique,
and hence $\underline{\dim}\,I(k)=\sum_{t\in K_k}e_t$. By \eqref{eq:gamma},
\[
 \gamma(\underline{\dim}\,I(k))
 =-\sum_{t\in K_k}e_t+\sum_{t\in K_k}\sum_{j\to t}e_j .
\]
If $j\to t$ with $t\in K_k$, then $j\in K_k\setminus\{k\}$, since
$\Gamma_1^\circ$ is acyclic. Conversely, every $j\in K_k\setminus\{k\}$ has
exactly one such arrow, namely the first arrow of its path to $k$, since the
underlying graph is a tree. Hence the formula follows.
\end{proof}

\subsubsection{Torsion-free classes and the induction}\label{subsubsection413} In this subsection we show that every $x\in\mathcal X$ lies in some $\mathcal S_d$. By Lemma~\ref{lem:finite-thin}(4) and Theorem~\ref{thm:recursion-cluster}(1),
\[
 m_{z_k}=m(e_k)=U_k,\quad m_{x_{I(k)}}=m(-e_k)=L_k,\quad(k\in I)
\]
so $z_k$ and $x_{I(k)}$ correspond to the fundamental modules $L(U_k)$ and
$L(L_k)$. These are KR modules, and hence $z_k,x_{I(k)}\in\mathcal S_0$ for
all $k\in I$.
For $x\in\mathcal X$ we set
\begin{align*}
 \mathcal E_x&:=\{Y\in\operatorname{mod}\Lambda:\ \langle g_x,\Delta(Y)\rangle\le0 \},\\
 \rho(x)&:=\bigl|\{[Y]:\ Y\text{ indecomposable},\ Y\notin\mathcal E_x\}\bigr|,
\end{align*}
where $[Y]$ denotes the isomorphism class of $Y$.
\begin{lemma}\label{lem:uniform-E}
Let $x\in\mathcal X$.
\begin{enumerate}[itemsep=0.5ex, topsep=0.5ex]
\item $\mathcal E_x$ is a torsion-free class.
\item If $x=x_M$, then $\mathcal E_x=\{Y\in\operatorname{mod}\Lambda:\operatorname{Ext}^1(Y,M)=0\}$.
\item If $x=z_k$, then $\mathcal E_x=\{Y\in\operatorname{mod}\Lambda: Y_k=0\}$.
\item $\rho(x)=0$ if and only if $x=x_{I(k)}$ for some $k\in I$.
\end{enumerate}
\end{lemma}
\begin{proof} \emph{For (1):} Clearly $0\in\mathcal E_x$, and $\mathcal E_x$ is closed under
subrepresentations. If $0\to Y'\to Y\to Y''\to0$ is exact with
$Y',Y''\in\mathcal E_x$ and $V\subseteq Y$, then $V\cap Y'\subseteq Y'$ and the
image $V''$ of $V$ in $Y''$ are subrepresentations with
$\underline{\dim}\,V=\underline{\dim}(V\cap Y')+\underline{\dim}\,V''$. Hence
$Y\in\mathcal E_x$.\medskip

\emph{For (2):} If $\operatorname{Ext}^1(Y,M)=0$ and $V\subseteq Y$, then
$\operatorname{Ext}^1(V,M)=0$, since $\Lambda$ is hereditary. Thus by
Lemma~\ref{lem:finite-thin}(3):
$$\langle g_{x},\underline{\dim}\,V\rangle=-\operatorname{hom}(V,M)\le0.$$ 
If $\operatorname{Ext}^1(Y,M)\neq0$, some
indecomposable direct summand $V$ of $Y$ satisfies
$\operatorname{Ext}^1(V,M)\neq0$, hence $\operatorname{Hom}(V,M)=0$ by the discussion after \eqref{exc}. Hence $\langle g_x,\underline{\dim}\,V\rangle=\operatorname{ext}(V,M)>0$.\medskip

\emph{For (3):} Since $g_{z_k}=e_k$ and
$\langle e_k,\underline{\dim}\,V\rangle=\dim V_k\ge0$, a representation $Y$
lies in $\mathcal E_x$ if and only if $V_k=0$ for all subrepresentations $V\subseteq Y$. \medskip

\emph{For (4):} By part (1), $\mathcal E_x$ is closed under direct sums, so $\rho(x)=0$ if and only if $\mathcal E_x$ contains all representations. By (3) we have $S(k)\notin\mathcal E_{z_k}$. By (2), we have $\mathcal E_{x_M}=\operatorname{mod}\Lambda$ if and only if $\operatorname{Ext}^1(Y,M)=0$ for all $Y$, i.e.\ if and only if
$M$ is injective. Hence $M\cong I(k)$ for some $k\in I$.
\end{proof}

For $x\in\mathcal X$ let 
$$\mathcal W_x:=\{x_W:\ W\text{ indecomposable and Ext-injective in }\mathcal E_x,\ x_W\neq x\}$$
\begin{proposition}\label{prop:dirdimn-1}
Let $x\in\mathcal X$. The following statements are true.
\begin{enumerate}[itemsep=0.5ex, topsep=0.5ex]
\item $\dim\Bigl(\sum_{y\in\mathcal W_x}D_{\operatorname{Newt}(F_y)}(g_x)\Bigr)
      \ge n-1$.
\item For every $y\in\mathcal W_x$ we have $\mathcal E_x\subseteq\mathcal E_y$,
      hence $\rho(y)\le\rho(x)$. If $\rho(x)\ge1$, then $\rho(y)<\rho(x)$.
\end{enumerate}
\end{proposition}
\begin{proof}
\emph{For (1):} Let
$\mathcal Z_x:=\{E\in\mathcal E_x:\langle g_x,\underline{\dim}\,E\rangle=0\}$.
We first show that $\{\underline{\dim}\,E: E\in\mathcal Z_x\}$
contains $n-1$ linearly independent vectors. If $x=z_k$, then $S(j)\in \mathcal Z_x$ for $j\neq k$ by Lemma~\ref{lem:uniform-E}(3). If $x=x_M$, then $\mathcal Z_x={}^{\perp_{0,1}}M$ by Lemma~\ref{lem:uniform-E}(2) and Lemma~\ref{lem:finite-thin}(3). Let $S_1',\dots,S_{n-1}'$ be the $n-1$ simple objects of ${}^{\perp_{0,1}}M$ (see the discussion in Subsection~\ref{subsubsection411}; note that they are in general not simple in $\operatorname{mod}\Lambda$). Since $\preceq$ is a partial order, we can
number them such that $S_i'\preceq S_j'$ implies $i\le j$. Then $\operatorname{Ext}^1(S_j',S_i')=0$ for $j\leq i$ by representation-directedness and \eqref{exc}. Moreover, $\operatorname{Hom}(S'_j,S'_i)=\delta_{ij}\mathbb C$ by Schur's
lemma, since ${}^{\perp_{0,1}}M$ is a full subcategory of $\operatorname{mod}\Lambda$ closed under kernels and cokernels. Hence the Euler form gives
$$\langle\underline{\dim}\,S'_j,\underline{\dim}\,S'_i\rangle_\Gamma
=\delta_{ij},\ \ j\le i$$
implying that the matrix $\bigl(\langle\underline{\dim}\,S'_j,\underline{\dim}\,S'_i\rangle_\Gamma\bigr)_{i,j}$ is unitriangular. Hence the vectors $\underline{\dim}\, S'_i$ are linearly independent. Now let $E\in \mathcal Z_x$ arbitrary. Applying Lemma~\ref{lem:torsionfree} to the torsion-free class $\mathcal{E}_x$ we obtain that $E$ is isomorphic to a subrepresentation of a finite direct sum $Y$ of indecomposable Ext-injective objects of $\mathcal E_x$. If $x=x_M$, we can assume without loss of generality that $M$ is not a direct summand of $Y$, since $\operatorname{Hom}(E,M)=0$. Hence $x_W\in \mathcal W_x$ for every indecomposable direct summand $W$ of $Y$. Since $Y\in \mathcal E_x$ we get 
$\langle g_x,\Delta(Y)\rangle\leq 0$ and by assumption $\langle g_x,\underline{\dim}\,E\rangle=0$. Therefore Lemma~\ref{lem:finite-thin}(2) and \eqref{eq:direction-space-minkowski} give
$$\underline{\dim}\,E\in  D_{\Delta(Y)}(g_x)\subseteq \sum_{y\in\mathcal W_x}D_{\operatorname{Newt}(F_y)}(g_x)$$
Together with the first part of the proof we obtain part (1).\medskip

\emph{For (2):} Let $y=x_W\in \mathcal W_x$. Since $W$ is Ext-injective in $\mathcal E_x$, Lemma~\ref{lem:uniform-E} gives $\mathcal{E}_x\subseteq \mathcal E_y$ and thus $\rho(y)\leq \rho(x)$. Now suppose that $\rho(x)\geq 1$. It suffices to find an indecomposable representation in $\mathcal E_y\setminus \mathcal E_x$. If $x=z_k$, then Lemma~\ref{lem:uniform-E}(2),(3) shows that $P(k)$ is such a representation (since $P(k)_k\neq 0$ and $P(k)$ is projective). Otherwise $x=x_M$, and $M$ is not injective by Lemma~\ref{lem:uniform-E}(4). Then $\tau^{-1}M$ is indecomposable, and the Auslander-Reiten formula shows
$$\operatorname{ext}(\tau^{-1}M,M)=\operatorname{hom}(M,M)\neq 0$$
and thus $\tau^{-1}M\notin \mathcal E_x$. Suppose that $\tau^{-1}M\notin \mathcal E_y$, in particular $W$ is not injective. As above, $\tau^{-1}W\notin \mathcal E_y$ (and hence also not contained in $\mathcal E_x$ by the inclusion) and $\tau^{-1}W\not\cong \tau^{-1}M$ since $M\not\cong W$. Hence
\[
\operatorname{hom}(\tau^{-1}W,\tau^{-1}M)=\operatorname{ext}(\tau^{-1}M,W)\neq 0,\ \ \operatorname{hom}(\tau^{-1}M,\tau^{-1}W)=\operatorname{ext}(\tau^{-1}W,M)\neq 0
\]
By representation-directedness, $\tau^{-1}W\cong \tau^{-1}M$ which is a contradiction.
\end{proof}

\begin{theorem}\label{thm:uniform-l1}
Let $\mathfrak g$ be of type $A_n$, $D_n$ or $E_n$, let $\ell=1$ and $\xi$ be a height function. Then 
\[\{x\in \mathcal{X}: \rho(x)\leq d\}\subseteq \mathcal S_d,\ \forall \  d\geq 0\]
In particular, 
$$\mathcal{X}=\mathcal{S}_d,\ \ \mathcal{M}^{(d)}=\{L(m_x): x\in \mathcal X\},\ \ \forall \ d\geq |\Phi^+|$$
and every prime simple module in $\mathcal{C}_1$ lies in $\mathcal{M}^{(d)}$ for some $d\geq 0$.
\end{theorem}
\begin{proof}
By Theorem~\ref{thm:recursion-cluster}(3) and Proposition~\ref{prop:finite-primes}, it suffices to prove the first assertion, which is by induction. Let $x\in \mathcal X$ with  $\rho(x)\leq d$. If $d=0$, then $x=x_{I(k)}$ for some $k\in I$ by Lemma~\ref{lem:uniform-E}(4) and thus $x\in\mathcal{S}_0$ (see the discussion at the beginning of Subsection~\ref{subsubsection413}); thus the induction begins. So suppose that $d\geq 1$ and let $y\in \mathcal W_x$. From Proposition~\ref{prop:dirdimn-1}(2) we obtain the following. If $\rho(x)=0$, then $\rho(y)\leq \rho(x)=0\leq d-1$ and if $\rho(x)\geq 1$, then $\rho(y)\leq \rho(x)-1\leq d-1$. Hence in either case
$$\rho(y)\leq d-1,\ \ \forall \ y\in \mathcal W_x$$
and the induction hypothesis gives $\mathcal W_x\subseteq \mathcal{S}_{d-1}$. Now we use Theorem~\ref{thm:recursion-cluster}(4) with $\mathcal{T}=\mathcal{W}_x$ and obtain with Proposition~\ref{prop:dirdimn-1}(1) that $g_x$ is an outward facet normal of $P_{\mathcal{S}_{d-1}}$. Hence $x\in \mathcal{S}_{d}.$
\end{proof}

\begin{remark}\label{rem:ell1-primes}
Combining Proposition~\ref{prop:finite-primes} with Lemma~\ref{lem:finite-thin}(1) and Theorem~\ref{thm:recursion-cluster}(1), we get the following explicit description of the prime simple modules in $\mathcal{C}_1$:  
$$L(U_iL_i),\ L(U_i),\ i\in I,\ \ L(m_{x_M}), \ \text{$M$ indecomposable},$$
where (see also Example~\ref{ex:ell1})
$$m_{x_M}=m(\gamma(\underline{\dim}\,M))=\prod_{i\in I}U_i^{(c_i)_+}L_i^{(-c_i)_+},
 \quad c_i=\sum_{i\to k}(\underline{\dim}\,M)_k-(\underline{\dim}\,M)_i$$
    
\end{remark}

\subsection{The pair \texorpdfstring{$(A_1,\ell)$}{(A1, l)} and computational cases}
The next lemma finishes the proof in rank one and arbitrary level.

\begin{lemma}\label{lem:finite-A1}
Let $\mathfrak g$ be of type $A_1$ and $\ell\ge1$. Then we have 
$$\mathcal M^{(0)}=\{L(m_x): x \text{ a  cluster variable}\}.$$ 

\end{lemma} 
\begin{proof}
For $\mathfrak{g}$ of type $A_1$, the cluster algebra $\mathcal{A}_{\ell}$ is of type $A_{\ell}$ and its cluster variables correspond precisely to the Kirillov--Reshetikhin modules whose highest monomials are products over non-empty intervals of
$Y_{1,\xi_1},Y_{1,\xi_1+2},\ldots,Y_{1,\xi_1+2\ell}$; see
\cite[Section~13.4]{HL10a}.
Since $\mathcal M^{(0)}$ consists of
all Kirillov--Reshetikhin modules in $\mathcal C_\ell$, the assertion
follows.
\end{proof}

We now consider the cases 
\[
  (\mathfrak g,\ell)\in\{(A_2,2),(A_2,3),(A_2,4),(A_3,2),(A_4,2)\}.
\]
By \eqref{eq:S-recursion} and Theorem~\ref{thm:recursion-cluster}(1), the sets $\mathcal S_d$ only depend on the $F$-polynomials and $g$-vectors of the elements of $\mathcal X$, and by Theorem~\ref{thm:recursion-cluster}(3) they describe the recursion. For every height function $\xi$, we determine $\mathcal X$ by iterated mutation and compute the sets $\mathcal S_d$ recursively using Theorem~\ref{thm:recursion-cluster}(4), until $\mathcal S_d=\mathcal X$; the computation is described in Appendix~\ref{app:computation}.

\begin{proposition}\label{prop:finite-exact}
For each of the pairs $(\mathfrak g,\ell)$ above and every height function $\xi$, we have
$\mathcal S_d=\mathcal X$ for all $d\ge d_0$, where $d_0$ is listed in the following table.
In particular, every prime simple module in $\mathcal C_\ell$ belongs to $\mathcal M^{(d)}$ for
some $d\ge0$, and $\mathcal M^{(d)}=\{L(m_x):x\in\mathcal X\}$ for all $d\ge d_0$.

\begin{center}
\begin{tabular}{c|c|c|c}
$(\mathfrak g,\ell)$&
cluster type&
$|\mathcal X|$&$d_0$\\
\hline
$(A_2,2)$&$D_4$&16&2\\
$(A_2,3)$&$E_6$&42&2\\
$(A_2,4)$&$E_8$&128&3\\
$(A_3,2)$&$E_6$&42&3\\
$(A_4,2)$&$E_8$&128&4\\
\end{tabular}
\end{center}
\end{proposition}

\begin{proof}
The first assertion is the outcome of the computation described in Appendix~\ref{app:computation}. The remaining assertions follow from
Theorem~\ref{thm:recursion-cluster}(3),
Corollary~\ref{cor:finite-stable}, and
Proposition~\ref{prop:finite-primes}, since the frozen
prime modules lie in $\mathcal M^{(0)}$.
\end{proof}

\subsection{The main theorem in finite cluster type}
We now summarize the results obtained so far in the following theorem.
\begin{theorem}\label{thm:finite-main}
Let $\mathfrak{g}$ be a finite-dimensional simple Lie algebra of simply-laced
type and let $\mathcal C_\ell$ be the associated Hernandez--Leclerc category
whose cluster algebra is of finite type. Let $P^{(d)}$ (resp.\
$\mathcal{M}^{(d)}$) be the polytopes (resp.\ collections of simple modules)
recursively defined in Subsection~\ref{sec:recursivecollections}. Then:
\begin{enumerate}[label=\textup{(\roman*)},itemsep=0.5ex, topsep=0.5ex]
\item every module in $\mathcal M^{(d)}$ is prime for all $d\ge0$;
\item every prime simple module belongs to $\mathcal M^{(d)}$ for some
      $d\geq 0$;
\item there exists $d_0\ge1$ such that $\mathcal M^{(d)}$ is the set of all
      non-frozen prime simple modules for~all~$d\ge d_0$.
\end{enumerate}
\end{theorem}

\begin{proof}
Part (i) is Corollary~\ref{cor:finite-facet-prime}. By
Proposition~\ref{prop:finite-primes}, the non-frozen prime simple modules are
the $L(m_x)$, $x\in\mathcal X$, and the frozen ones lie in $\mathcal M^{(0)}$.
By Corollary~\ref{cor:finite-stable}, it therefore suffices to show that
$\mathcal S_d=\mathcal X$ for some $d\ge0$. For $\ell=1$ this is
Theorem~\ref{thm:uniform-l1}, for $\mathfrak g$ of type $A_1$ it is
Lemma~\ref{lem:finite-A1} (with $d=0$), and for the remaining pairs
$(\mathfrak g,\ell)$ of finite cluster type it follows from
Proposition~\ref{prop:finite-exact}.
\end{proof}

\begin{remark}\label{rem:d0}
For $\ell=1$, Theorem~\ref{thm:uniform-l1} shows that there exists $d_0$ with
$\mathcal M^{(d)}=\{L(m_x):x\in\mathcal X\}$ for all $d\ge d_0$. In fact, the
bound $d_0=|\Phi^+|$ from Theorem~\ref{thm:uniform-l1} is far from sharp in
general, and the smallest such $d_0$ depends strongly on the type of
$\mathfrak g$ and on the height function $\xi$. One can show that $d_0=3$ suffices for $\mathfrak g$ of type $A_n$ and every
height function, and even $d_0=2$ if $\Gamma_1^\circ$ is linearly oriented.
For type $D_n$ with a unique sink, $d_0=3$ suffices, and for types $E_6$,
$E_7$, $E_8$ one can take $d_0=5$, $5$, $6$, respectively, whereas
$|\Phi^+|=36$, $63$, $120$.
\end{remark}

\section{Beyond finite cluster type}\label{sec:beyond}
The proof of Theorem~\ref{thm:finite-main} relies on the fact that every primitive outward
facet normal of $P^{(d)}$ is the $g$-vector of a cluster variable
(Theorem~\ref{thm:finite-fan}(2)), which is not available in infinite cluster type. As a first step, we study the two cases $(A_2,5)$ and $(D_4,2)$ of infinite cluster type, in which $P^{(1)}$ already has primitive
outward facet normals that are not $g$-vectors of cluster variables; we call them
\emph{non-cluster facet normals}. We determine all primitive outward facet normals of
$P^{(0)}$ and $P^{(1)}$ and show that all simple modules in $\mathcal M^{(1)}$ and
$\mathcal M^{(2)}$ are prime. Moreover, the modules corresponding to non-cluster facet normals are imaginary. Finally, we
compare them with previously known examples of imaginary modules; to the best of our
knowledge, one of them has not appeared in the literature before.

\subsection{Primeness criterion} The following lemma holds, with the same proof, for arbitrary finite-dimensional simple $\mathbf U_q$-modules; we formulate it in the setting of this paper.
\begin{lemma}\label{lem:squarefree-prime}
Let $m\in\mathcal Y$ be a dominant monomial and suppose that
\[
  [L(m)]^2=[L(m^2)]+[L(\tilde m)]
\]
holds in $K_0(\mathcal C)$, where $\tilde m$ is a square-free dominant monomial.
Then $L(m)$ is prime and imaginary.
\end{lemma}

\begin{proof}
For a finite-dimensional $\mathbf U_q$-module $V$ we denote by
$\operatorname{len}(V)$ its length, which only depends on $[V]\in K_0(\mathcal C)$. By assumption, $L(m)^{\otimes 2}$ has length $2$. Hence $L(m)$ is imaginary and $m\neq1$. Suppose that $L(m)$ is not prime. Then $L(m)\cong L(m')\otimes L(m'')$ for dominant monomials $m',m''\neq 1$ with $m'm''=m$. Since $K_0(\mathcal C)$ is commutative and the tensor product is exact, we get
\[
  [L(m)]^2=[L(m')]^2\,[L(m'')]^2,\quad
  2\ \ge\ \operatorname{len}\big(L(m')^{\otimes2}\big)\,
          \operatorname{len}\big(L(m'')^{\otimes2}\big).
\]
In particular, at least one of $L(m')$ and $L(m'')$ is real.
If $L(m')$ and $L(m'')$ were both real, then 
$L(m')^{\otimes 2}\otimes L(m'')^{\otimes 2}$ would be simple by
\cite{Hernandez2010Simple}. This is impossible, since its class is $[L(m)]^2$.
Hence, after possibly exchanging $m'$ and $m''$, the module $L(m')$ is real and
$L(m'')$ is imaginary. Thus $L(m'')^{\otimes2}$ has length exactly $2$, so that
$[L(m'')]^2=[L((m'')^2)]+[L(\hat m)]$ for some dominant monomial $\hat m$. Then
\[
  [L(m^2)]+[L(\tilde m)]=[L(m)]^2
  =[L((m')^2)\otimes L((m'')^2)]+[L((m')^2)\otimes L(\hat m)].
\]
Comparing lengths, both tensor products on the right are simple, and hence
isomorphic to $L(m^2)$ and $L((m')^2\hat m)$, respectively. Since the classes of
simple modules form a basis of $K_0(\mathcal C)$, we obtain
$\tilde m=(m')^2\hat m$. As $m'\neq1$, we get a contradiction.
\end{proof}

\subsection{Completeness criterion}\label{subsec:certificates}
In the examples we proceed in two steps to find the complete set of primitive outward facet normals. First, we verify for each vector $g$ in a list of
candidates that it is a primitive outward facet normal, using the rank test
\eqref{eq:exposed-face-rank}. Second, we show that the list is complete by
using the following lemma, which only involves values of the support
function.
\begin{lemma}\label{lem:facet-certificate}
Let $P\subseteq N_{\mathbb R}$ be a full-dimensional lattice polytope, let
$\mathcal G$ be a finite set of primitive outward facet normals of $P$, and let
\[
  H:=\{x\in N_{\mathbb R}:\ \langle g,x\rangle\le h_P(g)
      \ \text{for all } g\in\mathcal G\}.
\]
Assume that $H$ is bounded and that for every vertex $v$ of $H$ the set
$A(v):=\{g\in\mathcal G:\ \langle g,v\rangle=h_P(g)\}$ satisfies
\begin{equation}\label{eq:support-additivity}
  h_P\Bigl(\sum_{g\in A(v)}g\Bigr)=\sum_{g\in A(v)}h_P(g).
\end{equation}
Then $H=P$, and $\mathcal G$ is the set of all primitive outward facet
normals of $P$.
\end{lemma}

\begin{proof}
Clearly $P\subseteq H$. Let $v$ be a vertex of $H$ and set $u=\sum_{g\in A(v)}g$. We choose an element $p\in P$ with $\langle u,p\rangle=h_P(u)$.
Since $\langle g,p\rangle\le h_P(g)$ for all $g$, \eqref{eq:support-additivity}
forces $\langle g,p\rangle=h_P(g)=\langle g,v\rangle$ for all $g\in A(v)$. Since $v$ is a vertex of $H$, this is only possible for
$p=v$ (otherwise $v\pm \epsilon (p-v)\in H$ for some small $\epsilon>0$) and thus $v\in P$. Since $H$ is bounded, it is the convex hull of its
vertices, and hence $H\subseteq P$. Removing redundant inequalities from this description of $P$, the bijection in Subsection~\ref{subsection24} shows that every facet of $P$ is of the
form $F_P(g)$ with $g\in\mathcal G$. Since $P$ is full-dimensional, a facet
determines its primitive outward normal uniquely, so $\mathcal G$ is the set
of all primitive outward facet normals of $P$.
\end{proof}

\subsection{The pair \texorpdfstring{$(A_2,5)$}{(A2,5)}}
Let $\mathfrak g$ be of type $A_2$ and $\ell=5$. We choose the height function
$(\xi_1,\xi_2)=(-11,-10)$, so that
\[
  J_{\xi_1,5}=\{-11,-9,\dots,-1\},\qquad J_{\xi_2,5}=\{-10,-8,\dots,0\}.
\]
The lattice $N$ has rank $10$. We write $g\in N$ as
$(g_{1,1},\dots,g_{1,5};\,g_{2,1},\dots,g_{2,5})$ with respect to the basis
$\varepsilon_{i,p_{i,k}-1}$. The collection $\mathcal M^{(0)}$ contains $40$ non-frozen KR modules. In contrast to the finite cluster type, facet normals that are not cluster $g$-vectors already appear in the second recursion step.

\begin{proposition}\label{prop:beyond-A2-stage0}
The polytope $P^{(0)}$ has exactly $208$ facets. For every primitive outward
facet normal $g$ of $P^{(0)}$ there is $x\in\mathcal X$ with $g_x=g$ and
$m_x=m(g)$. In particular, every module in $\mathcal M^{(1)}$ is real and prime.
\end{proposition}

\begin{proof}
The normalized truncated $q$-characters of the $40$ non-frozen KR modules are
given by direct computations. Let $\mathcal G_0$ be the set of $g$-vectors of the $208$ cluster variables
listed in the data (see Appendix~\ref{app:computation}). Every $g\in\mathcal G_0$ is primitive, and the rank test
\eqref{eq:exposed-face-rank} shows that $F_{P^{(0)}}(g)$ is nine dimensional. Hence every $g\in\mathcal G_0$ is a primitive outward facet normal of $P^{(0)}$. For the
polyhedron $H$ of Lemma~\ref{lem:facet-certificate} with $P=P^{(0)}$ and
$\mathcal G=\mathcal G_0$, an investigation of its vertex graph shows that $H$ is
bounded and that \eqref{eq:support-additivity} holds at every vertex. Hence
$\mathcal G_0$ is the set of all primitive outward facet normals of $P^{(0)}$
by Lemma~\ref{lem:facet-certificate}. For $g\in\mathcal G_0$, the recorded mutation sequence produces $x\in\mathcal X$ with $g_x=g$ together with $F_x$ and $m_x$, and in all $208$ cases $m_x=m(g)$ (see Appendix~\ref{app:computation}). The last assertion follows since cluster variables correspond to real prime simple modules.
\end{proof}
By Proposition~\ref{prop:beyond-A2-stage0}, $\mathcal M^{(1)}$ consists of the
$208$ modules $L(m_x)$ with $g_x\in\mathcal G_0$ (see the proof). We determine the facets of $P^{(1)}$ in the same way as for $P^{(0)}$. In contrast to $\mathcal M^{(1)}$, four modules in $\mathcal M^{(2)}$ do not correspond to cluster variables; they are prime and imaginary.

\begin{theorem}\label{thm:beyond-A2-stage1}
The polytope $P^{(1)}$ has exactly $1040$ facets. For $1036$ of its primitive
outward facet normals $g$ there is $x\in\mathcal X$ with $g_x=g$ and
$m_x=m(g)$. The remaining four primitive outward facet normals are
\[
\begin{aligned}
 g_1&=(-1,-1,1,1,0;\ 0,1,0,-1,0),\quad g_2=(0,-1,-1,0,1;\ -1,0,1,1,0),\\
 g_3&=(0,1,0,-1,0;\ 0,-1,-1,1,1),\quad g_4=(-2,1,2,0,-1;\ 1,0,-2,-1,2),
\end{aligned}
\]
and $m(g_i)=m_i$ for $1\le i\le4$, where
\begin{equation}\label{eq:beyond-A2-residual-monomials}
\begin{aligned}
 m_1&=Y_{1,-7}Y_{1,-5}^{2}Y_{1,-3}\,Y_{2,-10}Y_{2,-8}Y_{2,-2}Y_{2,0},\\
 m_2&=Y_{1,-11}Y_{1,-9}^{2}Y_{1,-7}^{2}Y_{1,-5}\,
      Y_{2,-6}Y_{2,-4}^{2}Y_{2,-2}^{2}Y_{2,0},\\
 m_3&=Y_{1,-11}Y_{1,-9}Y_{1,-3}Y_{1,-1}\,Y_{2,-8}Y_{2,-6}^{2}Y_{2,-4},\\
 m_4&=Y_{1,-11}Y_{1,-5}^{2}Y_{1,-3}^{3}Y_{1,-1}\,
      Y_{2,-10}Y_{2,-8}^{3}Y_{2,-6}^{2}Y_{2,0}.
\end{aligned}
\end{equation}
The modules $L(m_1),\dots,L(m_4)$ are prime and imaginary. In particular,
$\mathcal M^{(2)}$ contains four prime imaginary modules, which do not
correspond to cluster variables.
\end{theorem}

\begin{remark}\label{rem:beyond-A2-literature}
The modules $L(m_i)$, $i=1,2,3$, in Theorem~\ref{thm:beyond-A2-stage1}
already occur explicitly in the literature and are proven to be imaginary. First, $m_1$ and $m_3$ are examples of the type-$A_2$ family constructed in \cite[Section~4.5]{BritoChari2023}. In their notation, let
\[
 \pi=\omega_{1,\mathbf b_1}\omega_{2,\mathbf b_2},\qquad
 \mathbf b_j=(b_j,b_j+2,\ldots,b_j+2r_j-2),
\]
with $b_1-3=b_2+2r_2-2$, and let ${}^{*}\pi$ be the dual monomial defined
there. Taking $r_1=r_2=2$, $b_2=-8$ and $b_1=-3$ gives ${}^{*}\pi\pi=m_3$.
After interchanging the two vertices of the $A_2$ Dynkin diagram, the choice
$b_2=-7$, $b_1=-2$ gives $m_1$. Three prime imaginary modules corresponding to
$\operatorname{Gr}(3,9)$ are listed in \cite[Example~5.2]{EarlyLi2025Prime}. Written in
the present spectral convention, their highest monomials are exactly $m_2$,
$m_1$, $m_3$, in the order presented there. We have not found $m_4$
explicitly in the literature.
\end{remark}
Recall that $M_{1,6},M_{2,6}$ are the dominant monomials of the frozen KR modules and the frozen correction is given as $m_4=m_{\rm raw}(g_4)\,M_{1,6}M_{2,6}$.

\begin{lemma}\label{lem:beyond-m4-square}
We have
\begin{equation}\label{eq:beyond-m4-square}
  [L(m_4)]^2=[L(m_4^2)]+[L(M_{1,6}M_{2,6})].
\end{equation}
\end{lemma}

\begin{proof}
We use the multisegment and tableau correspondences recalled in
Appendix~\ref{app:multisegment-tableau-methods}. By \eqref{eq:app-segment-to-Y} for $n=2$, the multisegment $\mathfrak m$ with $Y_{\mathfrak m}=m_4$ is
\[
 \mathfrak m=[-5,-5]+2[-2,-2]+3[-1,-1]+[0,0]+[-5,-4]+3[-4,-3]+2[-3,-2]+[0,1].
\]
The M{\oe}glin--Waldspurger algorithm \cite{MW86}
(see Appendix~\ref{app:zelevinsky-algorithm}) gives
\begin{equation}\label{eq:beyond-m4-dual}
 \mathfrak m^\#=2[-5,-3]+[-4,0]+[-4,-4]+[-3,0]
 +[-3,-1]+[-2,-2]+[1,1],
\end{equation}
and $(2\mathfrak m)^\#=2\mathfrak m^\#$. To associate a semistandard tableau with the dominant monomial corresponding to the dual multisegment $\mathfrak m^\#$, we use the correspondence of \cite{CDFL20} recalled in Appendix~\ref{app:modules-tableaux}, with $n=7$, $\ell=6$ and $\xi_i=i-12$, so that $N=15$ and $p_{i,k}=i+2-2k$. By \eqref{eq:app-segment-to-Y} for $n=7$ we have
\[
 m^\sharp:=Y_{\mathfrak m^\#}
 =Y_{1,1}Y_{1,-5}Y_{3,-5}Y_{4,-4}Y_{1,-9}Y_{5,-5}Y_{3,-9}^2.
\]
Recall that $C_{i,k}$ is the fundamental tableau consisting of a single column with entries
$\{k,k+1,\ldots,k+n+1\}\setminus\{k+n+1-i\}$
in increasing order
(see Appendix~\ref{app:modules-tableaux}).
Thus $T_{m^\sharp}$ has the columns
\begin{equation}\label{eq:beyond-m4-tableau-T}
 C_{1,1},\ C_{1,4},\ C_{3,5},\ C_{4,5},\ C_{1,6},\ C_{5,6},\ C_{3,7},\ C_{3,7}.
\end{equation}
Let $\mathfrak n:=\mathfrak d+\delta$, where
\[
 \mathfrak d:=\sum_{a=-5}^{0}\bigl([a,a]+[a,a+1]\bigr),\qquad
 \delta:=2[-5,-3]+3[-4,-2]+2[-3,-1]+[-1,1],
\]
so that the algorithm gives
\begin{equation}\label{eq:beyond-m4-n-dual}
\begin{aligned}
 \mathfrak n^\#={}&2[-5,-3]+2[-5,0]+[-4,-4]+[-4,-2]+[-4,-1]+[-4,1]\\
 &+[-3,-3]+[-3,-1]+[-3,0]+[-2,-2]+[1,1].
\end{aligned}
\end{equation}
With $n^\sharp:=Y_{\mathfrak n^\#}$ for $n=7$, the tableau $T_{n^\sharp}$ has the columns 
\begin{equation}\label{eq:beyond-m4-tableau-U}
 C_{1,1},\ C_{1,4},\ C_{1,5},\ C_{3,5},\ C_{4,5},\ C_{1,6},\ C_{3,6},\ C_{4,6},\ C_{6,6},\ C_{3,7},\ C_{3,7},\ C_{6,7},\ C_{6,7}.
\end{equation}
Let $F$ be the semistandard tableau with the columns $\{1,\ldots,8\}$, $\{4,\ldots,11\}$ and $\{5,\ldots,12\}$. Using the algorithm of \cite[Section~5.2.1]{LOPT26} (see also Appendix~\ref{app:chq-algorithm}) and straightening the products into standard monomials, we obtain
\begin{equation}\label{eq:beyond-m4-quantum-straightening}
\operatorname{ch}_t(T_{m^\sharp})^2=\operatorname{ch}_t\bigl(T_{(m^\sharp)^2}\bigr)+t^{53}\operatorname{ch}_t(T_{n^\sharp})\operatorname{ch}_t(F),
 \qquad \operatorname{ch}_t(F)=t^{-\beta(F)/2}P^t_F,
\end{equation}
and the complete expansions are recorded in the ancillary files. Specializing \eqref{eq:beyond-m4-quantum-straightening} at $t=1$ and applying $\pi$, which maps the Pl\"ucker coordinates of the three columns of $F$ to $1$, we obtain
\begin{equation}\label{eq:beyond-m4-straightening}
 \pi\bigl(\operatorname{ch}(T_{m^\sharp})\bigr)^2=\pi\bigl(\operatorname{ch}(T_{(m^\sharp)^2})\bigr)+\pi\bigl(\operatorname{ch}(T_{n^\sharp})\bigr).
\end{equation}
Under the isomorphism $K_0(\mathcal C_6)\otimes\mathbb C\cong\mathbb C[\operatorname{Gr}(8,15,\sim)]$ of \cite[Section~13]{HL10a} and the correspondence between $\pi(\ch(T_m))$ and $[L(m)]$ (see \cite[Theorems~3.17 and 5.8]{CDFL20}, \cite[Theorem~3.3]{DGL26} and Appendix~\ref{app:modules-tableaux}), this means that
\begin{equation}\label{eq:beyond-m4-A7}
 [L(m^\sharp)]^2=[L((m^\sharp)^2)]+[L(n^\sharp)]\quad\text{in } K_0(\mathcal C_6) \text{ for type } A_7.
 \end{equation}
 In $\mathcal R$ we can write $[Z(\mathfrak m^\#)]^2=\sum_{\mathfrak p}c_{\mathfrak p}[Z(\mathfrak p)]$ with $c_{\mathfrak p}\in\mathbb Z_{+}$, where $\mathfrak p$ runs over multisegments with $\operatorname{cont}(\mathfrak p)=2\operatorname{cont}(\mathfrak m^\#)$. Since this content is supported on $[-5,1]$, every segment of such $\mathfrak p$ has length at most $7$, so $\mathcal F_7[Z(\mathfrak p)]=[L(Y_{\mathfrak p})]$ by Appendix~\ref{app:multisegments-modules}. Applying $\mathcal F_7$ and comparing with \eqref{eq:beyond-m4-A7}, we obtain
\begin{equation}\label{eq:beyond-m4-R}
 [Z(\mathfrak m^\#)]^2=[Z(2\mathfrak m^\#)]+[Z(\mathfrak n^\#)]\quad\text{in }\mathcal R.
\end{equation}
The Zelevinsky involution is a ring automorphism of $\mathcal R$ mapping $[Z(\mathfrak p)]$ to $[Z(\mathfrak p^\#)]$ \cite{MW86,Zelevinsky1980}. Applying the involution to \eqref{eq:beyond-m4-R} and using $(2\mathfrak m)^\#=2\mathfrak m^\#$, we obtain
\[
 [Z(\mathfrak m)]^2=[Z(2\mathfrak m)]+[Z(\mathfrak n)].
\]
By Appendix~\ref{app:multisegments-modules} for $n=2$, we have $\mathcal F_2[Z(\mathfrak m)]=[L(m_4)]$, $\mathcal F_2[Z(2\mathfrak m)]=[L(m_4^2)]$ and $\mathcal F_2[Z(\mathfrak n)]=[L(Y_{\mathfrak d})]$, since $\mathfrak n_{\rm red}=\mathfrak d$. So the desired equation \eqref{eq:beyond-m4-square} in $K_0(\mathcal C_5)$ for type $A_2$ is obtained by observing that 
\[
 Y_{\mathfrak d}=\prod_{a=-5}^{0}Y_{1,2a-1}Y_{2,2a}=M_{1,6}M_{2,6}.
\]
\end{proof}
\begin{proof}[Proof of Theorem~\ref{thm:beyond-A2-stage1}]
As in the proof of Proposition~\ref{prop:beyond-A2-stage0}, the rank test \eqref{eq:exposed-face-rank} and Lemma~\ref{lem:facet-certificate}, applied to $P^{(1)}$ and a list of $1040$ candidate normals, show that $P^{(1)}$ has exactly $1040$ facets; the data are given in Appendix~\ref{app:computation}.
As in the proof of Proposition~\ref{prop:beyond-A2-stage0}, for $1036$ of these normals $g$ the recorded mutation sequences produce $x\in\mathcal X$ with $g_x=g$ and $m_x=m(g)$, and for the remaining four normals a direct computation gives $m(g_i)=m_i$, $1\le i\le 4$. By Remark~\ref{rem:beyond-A2-literature}, the modules $L(m_1)$, $L(m_2)$ and $L(m_3)$ are prime and imaginary. Finally, $L(m_4)$ is prime and imaginary by Lemmas~\ref{lem:squarefree-prime} and~\ref{lem:beyond-m4-square}.
\end{proof}

\subsection{The pair \texorpdfstring{$(D_4,2)$}{(D4,2)}}
Let $\mathfrak g$ be of type $D_4$, with the nodes numbered so that $2$ is the trivalent node, and let $\ell=2$. We choose the height function $(\xi_1,\xi_2,\xi_3,\xi_4)=(-5,-4,-3,-3)$, so that
\[
 J_{\xi_1,2}=\{-5,-3,-1\},\qquad J_{\xi_2,2}=\{-4,-2,0\},\qquad J_{\xi_3,2}=J_{\xi_4,2}=\{-3,-1,1\}.
\]
The lattice $N$ has rank $8$, and we write $g\in N$ as $(g_{1,1},g_{1,2};\,g_{2,1},g_{2,2};\,g_{3,1},g_{3,2};\,g_{4,1},g_{4,2})$ with respect to the basis $\varepsilon_{i,p_{i,k}-1}$. The collection $\mathcal M^{(0)}$ contains $20$ non-frozen KR modules.

As in the case $(A_2,5)$, we will see that facet normals which are not cluster $g$-vectors already appear in the second recursion step.

\begin{proposition}\label{prop:beyond-D4-stage0}
The polytope $P^{(0)}$ has exactly $40$ facets. For every primitive outward facet normal $g$ of $P^{(0)}$ there is $x\in\mathcal X$ with $g_x=g$ and $m_x=m(g)$. In particular, every module in $\mathcal M^{(1)}$ is real and prime.
\end{proposition}

\begin{proof}
We argue as in the proof of Proposition~\ref{prop:beyond-A2-stage0}, using the data of Appendix~\ref{app:computation}. The $g$-vectors of the $40$ cluster variables listed there are primitive outward facet normals of $P^{(0)}$ by the rank test \eqref{eq:exposed-face-rank}, there are no further ones by Lemma~\ref{lem:facet-certificate}, and for each such $g$ the recorded mutation sequence produces $x\in\mathcal X$ with $g_x=g$ and $m_x=m(g)$.
\end{proof}
By Proposition~\ref{prop:beyond-D4-stage0}, $\mathcal M^{(1)}$ consists of the $40$ modules $L(m_x)$, where $g_x$ runs over the primitive outward facet normals of $P^{(0)}$. In contrast to $\mathcal M^{(1)}$, two modules in $\mathcal M^{(2)}$ do not correspond to cluster variables; they are prime and imaginary.

\begin{theorem}\label{thm:beyond-D4-stage1}
The polytope $P^{(1)}$ has exactly $195$ facets. For $193$ of its primitive outward facet normals $g$ there is $x\in\mathcal X$ with $g_x=g$ and $m_x=m(g)$. The remaining two primitive outward facet normals are
\[
 g_A=(-1,0;\,-1,1;\,1,0;\,1,0),\qquad g_B=(0,0;\,1,-1;\,0,0;\,0,0),
\]
and $m(g_A)=m_A$, $m(g_B)=m_B$, where
\begin{equation}\label{eq:beyond-D4-residual-monomials}
 m_A=Y_{1,-5}Y_{1,-3}Y_{2,-2}Y_{3,1}Y_{4,1},\qquad m_B=Y_{2,-4}Y_{2,0}.
\end{equation}
The modules $L(m_A)$ and $L(m_B)$ are prime and imaginary. In particular, $\mathcal M^{(2)}$ contains two prime imaginary modules, which do not correspond to cluster variables.
\end{theorem}

\begin{remark}\label{rem:beyond-D4-literature}
Under the realization in \cite[Remark~8.4]{LeePark2026}, the imaginary element of the dual canonical basis constructed by Leclerc \cite[Section~2.6]{Leclerc2003Imaginary} (see \cite[Section~7.3]{LeePark2026}) corresponds to $L(Y_{2,5}Y_{2,1})$, and the spectral shift $Y_{i,r}\mapsto Y_{i,r-5}$ maps this module to $L(m_B)$. Hence $L(m_B)$ is imaginary. The primeness of $L(m_B)$ was proved in \cite[Section~11.3]{early2024tropical} and \cite[Section~6.4]{Sakamoto2025}. In \cite[Section~6.4]{Sakamoto2025}, where the trivalent node of $D_4$ is labelled $3$, the module $L(Y_{1,-1}Y_{1,1}Y_{3,2}Y_{2,5}Y_{4,5})$ is shown to be prime and imaginary; interchanging the labels $2$ and $3$ and applying the spectral shift $Y_{i,r}\mapsto Y_{i,r-4}$ maps it to $L(m_A)$. Thus $L(m_A)$ is prime and imaginary.
\end{remark}

\begin{proof}[Proof of Theorem~\ref{thm:beyond-D4-stage1}]
As in the proof of Proposition~\ref{prop:beyond-D4-stage0}, the rank test \eqref{eq:exposed-face-rank} and Lemma~\ref{lem:facet-certificate}, applied to $P^{(1)}$ and a list of $195$ candidate normals, show that $P^{(1)}$ has exactly $195$ facets; the data are given in Appendix~\ref{app:computation}. For $193$ of these normals $g$, the recorded mutation sequences produce $x\in\mathcal X$ with $g_x=g$ and $m_x=m(g)$, and for the remaining two a direct computation gives $m(g_A)=m_A$ and $m(g_B)=m_B$. The modules $L(m_A)$ and $L(m_B)$ are prime and imaginary by Remark~\ref{rem:beyond-D4-literature}.
\end{proof}

\appendix
\section{Computational data and verification}
\label{app:computation}
The ancillary files of the arXiv version contain the data and programs used in Sections~\ref{sec:facet-realization} and~\ref{sec:beyond}; this appendix describes what they contain and which statements they verify. All commands below are run from the directory of the corresponding case.

\subsection{Finite cluster type} 

All commands in this subsection are run from the directory
\texttt{finite\_ADE/} using Python~3 with the packages
\texttt{numpy}, \texttt{sympy}, and \texttt{networkx}.

\medskip
\noindent\textbf{Arbitrary height functions.}
Proposition~\ref{prop:finite-exact} concerns all height functions.
To compute the corresponding data for an arbitrary height function,
we provide the following two programs:
\begin{verbatim}
finite_ADE_newton_data_any_height_function.py
finite_ADE_cluster_mutations_any_height_function.py
\end{verbatim}
The height function is specified by the option \texttt{--xi}.
The programs generate the cluster data, recursion steps, facet
normals, and mutation sequences. For the five pairs
\[
 (A_2,2),\ (A_2,3),\ (A_2,4),\ (A_3,2),\ (A_4,2)
\]
in Proposition~\ref{prop:finite-exact} and the pairs
$(D_n,1)$, $4\le n\le 8$, and $(E_n,1)$, $n=6,7,8$, we verified the recursion for every
height function up to a common additive constant.
The verification for all these height functions can be
reproduced by running
\begin{verbatim}
python finite_ADE_newton_data_any_height_function.py \
  --sweep --all --workers 4 --out-dir all_height_exact
\end{verbatim}
This computation uses exact tropical mutations and
exposed-face dimension tests without expanding the full
$F$-polynomials. For example, for $(A_3,2)$ and the height function
$\xi=(-5,-4,-5)$, the complete data can be generated by
running the following commands:
\begin{verbatim}
python finite_ADE_cluster_mutations_any_height_function.py \
  --case A3_l2 --xi=-5,-4,-5 --out-dir generated --verify
python finite_ADE_newton_data_any_height_function.py \
  --case A3_l2 --xi=-5,-4,-5 --method full \
  --out-dir generated --verify-paths
\end{verbatim}
In this case, we have $(|\mathcal S_0|,\ldots,|\mathcal S_4|)
 =(15,26,38,42,42)$, and thus $\mathcal S_3=\mathcal X$.

\medskip
\noindent\textbf{Examples with fixed height functions.}
For each of the five pairs in
Proposition~\ref{prop:finite-exact} and, as examples
illustrating the general results of Subsection~\ref{subsec:ell1},
for $(D_n,1)$, $4\le n\le 8$, and $(E_n,1)$, $n=6,7,8$,
we also provide detailed computational data for a fixed
height function. The vertex numbering is as follows. In type $A_n$,
the vertices are numbered consecutively along the chain.
In type $D_n$, the vertices $1,\ldots,n-2$ form a chain,
with $n-1$ and $n$ attached to $n-2$.
In type $E_n$, the edges are
$\{1,3\},\{3,4\},\{2,4\}$ and
$\{i,i+1\}$ for $4\le i<n$.
With this numbering, the height functions used in
these examples are
\[
\begin{aligned}
 A_n:&\quad \xi_i=i-2\ell-2,\\
 D_n:&\quad \xi_i=i-4\ (1\le i\le n-2),\quad
 \xi_{n-1}=\xi_n=n-5,\\
 E_n:&\quad \xi_1=-3,\quad \xi_2=0,\quad
 \xi_i=i-5\ (3\le i\le n).
\end{aligned}
\]
The computational results for these height functions are
recorded in the accompanying TXT files.
The directory \texttt{finite\_ADE/} also contains CSV files
with the cluster $g$-vectors, $F$-polynomials, highest
$l$-weights and recursion steps, together with a mutation
sequence for each cluster variable.
The following commands run the regression tests
and verify the recorded mutation sequences:
\begin{verbatim}
python finite_ADE_newton_data.py --self-test
python finite_ADE_cluster_mutations.py --verify-all
\end{verbatim}
The complete CSV tables, including the mutation sequences,
can be regenerated from the initial seeds by running
\begin{verbatim}
python finite_ADE_newton_data.py --paper-data-dir data
\end{verbatim}

\subsection{Type \texorpdfstring{$A_2$}{A2} at level five}

The directory \texttt{A2\_l5/} contains the data and programs
for Proposition~\ref{prop:beyond-A2-stage0} and
Theorem~\ref{thm:beyond-A2-stage1}: the $208$ facets of
$P^{(0)}$, the $1040$ facets of $P^{(1)}$, and mutation
sequences for the $208$ facet normals of $P^{(0)}$ and
for the $1036$ facet normals of $P^{(1)}$ that are
cluster $g$-vectors.
The following commands verify the facet data and the
recorded mutation sequences:
\begin{verbatim}
python a2l5_newton_data.py --verify-n0 --verify-n1
python a2l5_cluster_mutations.py --verify
\end{verbatim}
The first command computes the value $h_P(g)$ of the
support function for each recorded normal $g$ and checks
the rank condition \eqref{eq:exposed-face-rank}.
The second verifies the $F$-polynomials and mutation
sequences of the cluster variables corresponding to
the $208$ facet normals of $P^{(0)}$, and the mutation
sequences for the $1036$ facet normals of $P^{(1)}$
that are cluster $g$-vectors.
It also computes the highest $l$-weights along the
recorded mutation sequences using the extended exchange
matrices and verifies that $m_x=m(g)$. The completeness of the facet lists of $P^{(0)}$ and
$P^{(1)}$ is verified using Lemma~\ref{lem:facet-certificate}.
For $P=P^{(0)}$ and $P=P^{(1)}$, let $H$ be the
polyhedron cut out by the recorded supporting inequalities.
The commands
\begin{verbatim}
python a2l5_newton_data.py --exhaust-n0 --fresh
python a2l5_newton_data.py --exhaust-n1 --fresh
\end{verbatim}
verify that $H$ is bounded, compute all vertices of $H$
by an exact traversal, and check
\eqref{eq:support-additivity} for the corresponding
sets $A(v)$.

\subsection{Type \texorpdfstring{$D_4$}{D4} at level two}

The directory \texttt{D4\_l2/} contains the data and programs
for Proposition~\ref{prop:beyond-D4-stage0} and
Theorem~\ref{thm:beyond-D4-stage1}: the $20$ non-frozen
KR modules, the $40$ facets of $P^{(0)}$, the $195$
facets of $P^{(1)}$, and mutation sequences for the $40$
facet normals of $P^{(0)}$ and for the $193$ facet normals
of $P^{(1)}$ that are cluster $g$-vectors.
The following commands verify the facet data and the
recorded mutation sequences:
\begin{verbatim}
python d4_l2_newton_data.py --verify-n0 --verify-n1
python d4_l2_cluster_mutations.py --verify
\end{verbatim}
The first command computes the value $h_P(g)$ of the
support function for each recorded normal $g$ and checks
the rank condition \eqref{eq:exposed-face-rank}.
The second verifies the $F$-polynomials and mutation
sequences of the $20$ non-frozen KR modules and of the
cluster variables corresponding to the $40$ facet normals
of $P^{(0)}$, as well as the mutation sequences for the
$193$ facet normals of $P^{(1)}$ that are cluster
$g$-vectors.
It also computes the highest $l$-weights along the
recorded mutation sequences using the extended exchange
matrices and verifies that $m_x=m(g)$. The completeness of the facet lists of $P^{(0)}$ and
$P^{(1)}$ is verified using Lemma~\ref{lem:facet-certificate}.
For $P=P^{(0)}$ and $P=P^{(1)}$, let $H$ be the
polyhedron cut out by the recorded supporting inequalities. The commands
\begin{verbatim}
python d4_l2_newton_data.py --exhaust-n0
python d4_l2_newton_data.py --exhaust-n1
\end{verbatim}
verify that $H$ is bounded, compute all vertices of $H$,
and check \eqref{eq:support-additivity} for the
corresponding sets $A(v)$.
The candidate vertices are first obtained by numerical
enumeration and then verified exactly.
The completeness of the vertex list is certified by
checking that the corresponding normal cones cover
the ambient space.

\section{Multisegments, tableaux, and dual canonical bases}
\label{app:multisegment-tableau-methods}

This appendix recalls the standard correspondences and algorithms used in
Section~\ref{sec:beyond}. Throughout this appendix, we assume that $\mathfrak{g}$ is of type $A_n$ with index set $I=\{1,\dots,n\}$ and $n\geq 1$ arbitrary.

\subsection{Multisegments}
\label{app:multisegments-modules}
A \emph{multisegment} is a finite formal sum
$\mathfrak m=\sum_{r=1}^h[a_r,b_r]$, possibly with repetitions, 
of integer intervals $[a_r,b_r]$ with $a_r\le b_r$. Its degree
and content are
\[
 |\mathfrak m|=\sum_{r=1}^h(b_r-a_r+1),\qquad
 \operatorname{cont}(\mathfrak m)(j)
   =|\{r:a_r\le j\le b_r\}|,\quad j\in\mathbb Z.
\]
Let $\mathbb F$ be a non-Archimedean local field and $\nu=|\cdot|_{\mathbb F}$.
Irreducible smooth representations of $\mathrm{GL}_d(\mathbb F)$, $d\ge0$, with
cuspidal support in $\nu^{\mathbb Z}$ are classified by multisegments,
$\mathfrak m\mapsto Z(\mathfrak m)$ \cite{Zelevinsky1980}. Let $\mathcal R$ be
the direct sum over $d\ge0$ of the Grothendieck groups of the categories of
smooth representations of finite length of $\mathrm{GL}_d(\mathbb F)$ with
cuspidal support in $\nu^{\mathbb Z}$. Normalized parabolic induction makes
$\mathcal R$ a commutative ring \cite{Zelevinsky1980}. The spectral convention used here is
\begin{equation}\label{eq:app-segment-to-Y}
 [a,b]\longleftrightarrow Y_{b-a+1,a+b-1},\qquad
 Y_{i,s}\longleftrightarrow
 \left[\frac{s-i+2}{2},\frac{s+i}{2}\right]
 \quad 1\le i\leq n, \quad  s\equiv i\pmod 2.
\end{equation}
Thus multisegments whose segments have length at most $n$ correspond
bijectively to dominant monomials in the variables $Y_{i,s}$ with
$1\le i\le n$ and $s\equiv i\pmod 2$; we denote by $Y_{\mathfrak m}$ the
monomial corresponding to $\mathfrak m$. These are the highest monomials of
the simple modules in one of the two parity subcategories of
Section~\ref{sec:beyond}, which contains $\mathcal C_\ell$ if
$\xi_i\equiv i\pmod 2$ for all $i\in I$. The quantum affine Schur--Weyl duality \cite{ChariPressley1996} yields a ring homomorphism $\mathcal F_n\colon\mathcal R\to K_0(\mathcal C)$ such that $\mathcal F_n[Z(\mathfrak m)]$ is zero or the class of a simple module \cite[Section~3.1 and Propositions~3.1, 3.2]{BittmannLi2022}. Moreover, by \cite[Proposition~3.2]{BittmannLi2022}, whose spectral convention differs from \eqref{eq:app-segment-to-Y} by replacing each segment $[a,b]$ by $[-b,-a]$ and shifting the spectral parameter by one, we have
\[
 \mathcal F_n[Z(\mathfrak m)]=
 \begin{cases}
  0, & \text{if $\mathfrak m$ contains a segment of length $>n+1$},\\[2pt]
  [L(Y_{\mathfrak m})], & \text{if $\mathfrak m=[a,b]$ with $b-a+1\le n$},\\[2pt]
  1, & \text{if $\mathfrak m=[a,b]$ with $b-a=n$}.
 \end{cases}
\]
We claim that $\mathcal F_n[Z(\mathfrak m)]=[L(Y_{\mathfrak m_{\rm red}})]$ for
every multisegment $\mathfrak m$ all of whose segments have length at most
$n+1$, where $\mathfrak m_{\rm red}$ is obtained from $\mathfrak m$ by
removing the segments of length $n+1$.  Let $\mathfrak{m}=\Delta_1+\cdots+\Delta_r$. By \cite{Zelevinsky1980}, we have in $\mathcal R$
\[
  [Z(\Delta_1)]\cdots[Z(\Delta_r)]
  =[Z(\mathfrak m)]+\sum_{\mathfrak m''}c_{\mathfrak m''}[Z(\mathfrak m'')],
  \qquad c_{\mathfrak m''}\in\mathbb Z_{+},
\]
where $\mathfrak m''$ runs over multisegments with $\operatorname{cont}(\mathfrak m'')=\operatorname{cont}(\mathfrak m)$ that are strictly smaller than $\mathfrak m$ in Zelevinsky's partial order. Applying
$\mathcal F_n$ gives
\[
  \prod_{|\Delta_i|\le n}[L(Y_{\Delta_i})]
  =\mathcal F_n[Z(\mathfrak m)]+\sum_{\mathfrak m''}c_{\mathfrak m''}\,
   \mathcal F_n[Z(\mathfrak m'')].
\]
On the left-hand side, $[L(Y_{\mathfrak m_{\rm red}})]$ occurs exactly once in
the expansion in the basis of simple classes of $K_0(\mathcal C)$. By induction, each $\mathcal F_n[Z(\mathfrak m'')]$ is zero or equal to $[L(Y_{\mathfrak m''_{\rm red}})]$, and
$Y_{\mathfrak m''_{\rm red}}\neq Y_{\mathfrak m_{\rm red}}$, since
$\mathfrak m''\neq\mathfrak m$ have the same content and a multisegment
consisting of segments of length $n+1$ is determined by its content. Since
$\mathcal F_n[Z(\mathfrak m)]$ is zero or the class of a simple module, the claim follows.

\subsection{The Zelevinsky involution}
\label{app:zelevinsky-algorithm}

The Zelevinsky involution is an involution on the multisegment
parametrization of irreducible representations \cite{Zelevinsky1980}.
It is computed by the following form of the M\oe glin--Waldspurger algorithm \cite{MW86}. Start with a nonempty multisegment $\mathfrak m$, and let $e$ be its largest
right endpoint. Among the segments ending at $e$, choose $[a_e,e]$ with $a_e$
as large as possible. If a segment ending at $e-1$ has left endpoint strictly
smaller than $a_e$, choose among them one with the largest left endpoint, say
$[a_{e-1},e-1]$. Continue in the same way with $e-2,e-3,\ldots$, requiring
$a_e>a_{e-1}>\cdots>a_p$, and stop when no such choice is possible. Record the segment $[p,e]$. Replace each selected segment $[a_j,j]$ by
$[a_j,j-1]$ if $a_j<j$ or delete the segment if $a_j=j$, and keep all other segments.
Repeat until the multisegment is empty; the sum of the recorded segments is
$\mathfrak m^\#$. Each step lowers the degree, the procedure preserves content
and degree, and $(\mathfrak m^\#)^\#=\mathfrak m$. For example,
\[
 \bigl([0,0]+[-1,-1]\bigr)^\#=[-1,0],\qquad [-1,0]^\#=[0,0]+[-1,-1].
\]

\subsection{Tableaux}\label{app:modules-tableaux}
Fix a height function $\xi$ with $\xi_{i+1}=\xi_i+1$ for $1\le i<n$ and $\xi_1$ odd, and set $N=n+\ell+2$. Let $P_J$, $J\subseteq\{1,\ldots,N\}$ with $|J|=n+1$, be the Pl\"ucker coordinates on $\operatorname{Gr}(n+1,N)$, and define the quotient and projection respectively 
\[
 \pi: \mathbb C[\operatorname{Gr}(n+1,N)]\longrightarrow\mathbb C[\operatorname{Gr}(n+1,N,\sim)]
 :=\mathbb C[\operatorname{Gr}(n+1,N)]/
 \bigl\langle P_{i,i+1,\ldots,i+n}-1:\ 1\le i\le N-n\bigr\rangle.
\]
By \cite[Section 13]{HL10a} (see also \cite[Section~3]{CDFL20}),
there is an isomorphism
$K_0(\mathcal C_\ell)\otimes\mathbb C
 \cong\mathbb C[\operatorname{Gr}(n+1,N,\sim)]$.
Under this isomorphism, the class of a simple module $L(m)$
corresponds to $\pi(\operatorname{ch}(T_m))$, where
$\operatorname{ch}(T_m)$ is the dual canonical basis element
of $\mathbb C[\operatorname{Gr}(n+1,N)]$ indexed by $T_m$
(see \cite[Theorems~3.17 and 5.8]{CDFL20} and
\cite[Theorem~3.3]{DGL26}).
The rectangular semistandard tableau $T_m$ is constructed
as follows. To $Y_{i,p_{i,k}}$, $1\le i\le n$, $1\le k\le \ell+1$, we attach the $(n+1)$-element set
\begin{equation}\label{eq:app-column}
 C_{i,k}:=\{k,k+1,\ldots,k+n+1\}\setminus\{k+n+1-i\}\subseteq\{1,\ldots,N\},
\end{equation}
which we regard as a one-column tableau by writing its elements in increasing order from top to bottom. One checks that $C_{i,k}\le C_{i',k'}$ entrywise if $k<k'$, or if $k=k'$ and $i\le i'$. For $m=Y_{i_1,p_{i_1,k_1}}\cdots Y_{i_r,p_{i_r,k_r}}$ with the factors ordered such that $C_{i_1,k_1}\le\cdots\le C_{i_r,k_r}$, the tableau $T_m$ has the columns $C_{i_1,k_1},\ldots,C_{i_r,k_r}$ from left to right. Up to a spectral shift this is the correspondence of \cite[Lemma~3.9 and Theorem~3.17]{CDFL20}.

\subsection{The quantum Grassmannian}\label{app:quantum-ch-tableau} 
Let $t^{1/2}$ be a formal variable and let $\mathcal O_t\bigl(\mathbb C^{(n+1)\times N}\bigr)$ be the quantized coordinate ring of $(n+1)\times N$ matrices over $\mathbb C[t^{\pm1/2}]$, with generators $x_{ij}$, $1\le i\le n+1$, $1\le j\le N$, as in \cite{KellyLenaganRigal2004} and \cite[Section~2.1]{LOPT26} with $q=t$. For $I=\{i_1<\cdots<i_{n+1}\}\subseteq\{1,\ldots,N\}$, the quantum minor is
\[
 \Delta^t_I=\sum_{w\in S_{n+1}}(-t)^{\ell(w)}\,x_{1,i_{w(1)}}\cdots x_{n+1,i_{w(n+1)}}.
\]
The quantum Grassmannian $\mathcal O_t(\operatorname{Gr}(n+1,N))$ is the subalgebra generated by the $\Delta^t_I$. For a rectangular semistandard tableau $T$ with $n+1$ rows and entries in $\{1,\ldots,N\}$, we define the standard monomial $P^t_T:=\Delta^t_{I_1}\cdots\Delta^t_{I_h}$, where $I_1,\ldots,I_h$ are the columns of $T$ from left to right. The standard monomials form a $\mathbb C[t^{\pm1/2}]$-basis of $\mathcal O_t(\operatorname{Gr}(n+1,N))$ (see \cite[Corollary~2.8]{KellyLenaganRigal2004}). Let $f\mapsto\overline f$ be the ring anti-automorphism of $\mathcal O_t\bigl(\mathbb C^{(n+1)\times N}\bigr)$ with $\overline{t^{1/2}}=t^{-1/2}$ and $\overline{x_{ij}}=x_{ij}$; it preserves $\mathcal O_t(\operatorname{Gr}(n+1,N))$ and fixes every $\Delta^t_I$ \cite[Appendix~B.2]{LOPT26}. For $T$ with $h$ columns and content
$\operatorname{cont}(T)=(\gamma_1,\dots,\gamma_N)$,
where $\gamma_s$ is the number of entries of $T$ equal to $s$,
the normalization factor obtained in
\cite[Lemma~4.13 and Appendix~B.2]{LOPT26}
from Brundan's relation between the two bar involutions
\cite[Theorem~16 and Remark~17]{Brundan2006}
is given by
\[
 \beta(T)=(n+1)\binom h2
 -\sum_{s=1}^N\binom{\gamma_s}{2}
 =\frac{(n+1)h^2-\sum_{s=1}^N\gamma_s^2}{2}.
\]
For semistandard tableaux $S,T$ of the same shape and content, write $S\preceq T$ if $c_{r,b}(S)\le c_{r,b}(T)$ for all $r,b$, where $c_{r,b}(T)$ denotes the number of entries $\le b$ in the first $r$ rows of $T$ \cite[Section~2]{Brundan2006} (see also \cite[Section~2.4]{LOPT26}). 
For every semistandard tableau $T$ as above there is a unique element $\operatorname{ch}_t(T)\in \mathcal O_t(\operatorname{Gr}(n+1,N))$ such that
\begin{equation}\label{eq:app-chq-characterization}
\overline{\operatorname{ch}_t(T)}=\operatorname{ch}_t(T),\ \ \operatorname{ch}_t(T)\in t^{-\beta(T)/2}\Bigl(P^t_T+\sum_{\substack{S\prec T\\\operatorname{cont}(S)=\operatorname{cont}(T)}}t^{-1}\mathbb Z[t^{-1}]\,P^t_S\Bigr).
\end{equation}
The elements form the dual canonical basis of $\mathcal O_t(\operatorname{Gr}(n+1,N))$ (see \cite{Brundan2006} and \cite[Definition~2.4 and Proposition~B.1]{LOPT26}).
We write $\operatorname{ch}(T)\in\mathbb C[\operatorname{Gr}(n+1,N)]$ for the specialization of $\operatorname{ch}_t(T)$ at $t=1$.

\subsection{An algorithm for \texorpdfstring{$\operatorname{ch}_t(T)$}{cht(T)}}\label{app:chq-algorithm} Brundan \cite[Remark~14 and Theorem~26]{Brundan2006}
expressed the transition coefficients between the standard
monomial basis and the dual canonical basis in terms of
Kazhdan--Lusztig polynomials.
In this paper, we use the recursive procedure described in
\cite[Section~5.2.1]{LOPT26}, based on the characterization
of the dual canonical basis by bar invariance and
triangularity (see \cite[Sections~5--7]{Brundan2006}
and \cite[Proposition~B.1]{LOPT26}).
The computation is carried out directly in the quantum
Grassmannian using normalized standard monomials and
quantum straightening relations, without explicitly
computing Kazhdan--Lusztig polynomials.
For completeness, we recall the procedure in our notation. Fix a semistandard tableau $T$, set $\widetilde P^t_S:=t^{-\beta(S)/2}P^t_S$ for all semistandard tableaux $S$ with $\operatorname{cont}(S)=\operatorname{cont}(T)$, and assume that $\operatorname{ch}_t(S)$ is known for all $S\prec T$ with $\operatorname{cont}(S)=\operatorname{cont}(T)$ (note that $S$ and $T$ are rectangular tableaux of fixed
column height, so equality of contents implies equality
of shapes). Since $\beta(S)$ depends only on $\operatorname{cont}(S)$, \eqref{eq:app-chq-characterization} and induction on $\prec$ show that
\[
 \widetilde P^t_T=\operatorname{ch}_t(T)+\sum_{\substack{S\prec T\\ \operatorname{cont}(S)=\operatorname{cont}(T)}}e_{T,S}(t)\operatorname{ch}_t(S),\qquad e_{T,S}(t)\in t^{-1}\mathbb Z[t^{-1}].
\]
Applying the bar map, which fixes every $\operatorname{ch}_t(S)$, gives
\[
 \overline{\widetilde P^t_T}-\widetilde P^t_T=\sum_{\substack{S\prec T\\ \operatorname{cont}(S)=\operatorname{cont}(T)}}d_{T,S}(t)\operatorname{ch}_t(S),\qquad d_{T,S}(t):=e_{T,S}(t^{-1})-e_{T,S}(t).
\]
Hence $c_{T,S}(t):=-e_{T,S}(t)$ is the sum of the terms of $d_{T,S}(t)$ with negative powers of $t$, and
\[
 \operatorname{ch}_t(T)=\widetilde P^t_T+\sum_{\substack{S\prec T\\ \operatorname{cont}(S)=\operatorname{cont}(T)}}c_{T,S}(t)\operatorname{ch}_t(S).
\]
The coefficients $d_{T,S}(t)$ are computed as follows: straightening expresses $\overline{\widetilde P^t_T}-\widetilde P^t_T$ as a linear combination of the $\widetilde P^t_S$. If $S$ is maximal with respect to $\prec$ among the tableaux occurring, the coefficient of $\widetilde P^t_S$ equals $d_{T,S}(t)$, and we subtract $d_{T,S}(t)\operatorname{ch}_t(S)$ and repeat until $0$ remains.

\subsection*{AI use disclosure}
ChatGPT 5.6 was used as an auxiliary tool to assist with writing computer programs. 
All mathematical ideas presented in this paper are those of the authors. 
The authors take full responsibility for the validity of the results and the correctness of proofs.

\subsection*{Data Availability Statement.}
The computational data and Python programs used in this
study are available as ancillary files accompanying
the arXiv version of this paper.

\bibliographystyle{plain}
\bibliography{bibfile.bib}

\end{document}